\documentclass[11pt]{article}

\usepackage[utf8]{inputenc}
\usepackage{amsmath, amssymb, amsfonts, mathrsfs, array, booktabs, multirow, amsthm, indentfirst}
\usepackage{graphicx}
\usepackage{caption}
\usepackage{geometry}
\usepackage{times}
\usepackage{float}
\usepackage{xcolor}
\usepackage{ragged2e}
\usepackage{csquotes}
\usepackage{longtable}
\usepackage{authblk}
\usepackage{orcidlink}
\usepackage{hyperref}
\theoremstyle{plain}
\newtheorem{theorem}{Theorem}[section]
\newtheorem{proposition}[theorem]{Proposition}
\newtheorem{lemma}[theorem]{Lemma}
\newtheorem{corollary}[theorem]{Corollary}
\newcounter{algorithm}
\theoremstyle{definition}
\newtheorem{definition}[theorem]{Definition}

\newtheorem{assumption}[theorem]{Assumption}

\theoremstyle{remark}
\newtheorem{remark}[theorem]{Remark}

\title{Piecewise-Regular Polar Curves with Puiseux-Type Cusps}

\date{}

\author[1,*]{\orcidlink{0000-0002-8592-248X}\ Yomber Montilla}
\author[2]{\orcidlink{0009-0004-5856-1860}\ R. Omar Rodriguez}
\author[3]{\orcidlink{0009-0003-0423-4971}\ Brexys Linares}

\affil[1]{Facultad de Ciencias de la Ingenier\'ia, Universidad T\'ecnica Estatal de Quevedo, 120550 Quevedo, Ecuador. \texttt{ymontillal@uteq.edu.ec}}
\affil[2]{Decanato de Ciencias y Tecnolog\'ia, Universidad Centroccidental Lisandro Alvarado, 3001 Barquisimeto, Venezuela. \texttt{romar4473@gmail.com}}
\affil[3]{Facultad de Ciencias Pecuarias y Biol\'ogicas, Universidad T\'ecnica Estatal de Quevedo, 120550 Quevedo, Ecuador. \texttt{blinaresr@uteq.edu.ec}}
\affil[*]{Corresponding author.}

\begin{document}

\maketitle

\begin{abstract}

We develop a geometric and asymptotic framework for approximating the arc length of polar curves by inscribed polygonal lines. An exact representation of each polygonal segment is first obtained in terms of the polar direction of the normal to its supporting line. For smooth regular curves, the classical second-order convergence of the accumulated chord length is recovered in polar coordinates. The analysis is then extended to continuous piecewise-regular curves with finitely many divergent Puiseux cusps. Through an exact decomposition of each chord into radial and angular parts, we show that the apparently dominant singular contributions cancel exactly by telescoping, and that the leading error term is no longer of order $h^2$, as for regular curves, but of order $h^{p^\star}$ with an explicit negative coefficient, where $p^\star=2-\alpha^\star\in(1,2)$ and $\alpha^\star$ is the largest leading one-sided Puiseux exponent. Generalized Euler–Maclaurin expansions for algebraic singularities provide, in addition, a formal description of the full error spectrum, in which fractional exponents determined by the Puiseux exponents are interleaved with the even powers of the regular case; this spectrum underlies a generalized Richardson–Romberg extrapolation. The resulting asymptotic formulas also yield refinement estimates and scale-invariant comparison criteria. The theory is illustrated with Gielis curves, for which the effective error spectrum and the dominant convergence order are determined explicitly from the curve parameters, and the extrapolated lengths agree with reference values to within $6\times10^{-11}$.

{\sloppy\noindent\textbf{Keywords:} Polar curves; arc length; polygonal approximation; Puiseux cusps; generalized Euler--Maclaurin expansion; Richardson--Romberg extrapolation; Gielis curves.\par}
\end{abstract}

\section{Introduction}

The computation of arc length is a classical problem in geometry and numerical analysis. For a sufficiently regular planar curve $\mathscr{C}$, its length is defined by the integral of its speed. In the particular case of a polar curve $r=r(\theta)$, this reduces to the classical expression
\begin{equation}\label{eq:arc-length-integral}
   L=\int_{\theta_a}^{\theta_b } v(\theta)d\theta\ ,\qquad v(\theta)= \sqrt{r^2(\theta)+ r^{\prime 2}(\theta)}.
\end{equation}
Although this formula is conceptually simple, its direct evaluation may become analytically cumbersome and, in many relevant families of curves, cannot be expressed in elementary form. This has motivated the development of geometric and numerical alternatives in which the curve is sampled at a finite set of points and its length is approximated by that of the corresponding inscribed polygon.

Polygonal and point-based approximations of arc length have been studied extensively. In particular, Floater and Rasmussen investigated derivative-free estimators constructed solely from point evaluations of a parametric curve \cite{floater2006}. Subsequently, Floater, Rasmussen and Reif \cite{floater2007} established a detailed asymptotic theory for the accumulated chord length associated with uniform partitions of smooth regular curves. They proved that the polygonal approximation admits an expansion in even powers of the discretization parameter and showed that repeated Richardson--Romberg extrapolation can consequently produce length estimates of arbitrarily high order. Other high-order approaches to arc-length computation have been developed using spline approximation and numerical quadrature; for example, Saidi and Abbadi \cite{saidi2024} obtained fourth-order schemes based on quadratic and cubic spline quasi-interpolants. Thus, for smooth regular curves, a variety of numerical approaches are available, and the convergence and asymptotic structure of accumulated chord-length approximations are well understood.

Beyond the smooth regular setting, arc-length computation has also been considered for geometrically more complex curves, particularly in computer-aided geometric design. Gravesen \cite{gravesen1997} studied adaptive subdivision strategies for Bézier curves using geometric estimates based on chord and control-polygon lengths, while Vincent and Forsey \cite{vincent2001} developed a derivative-free method based on circular-arc approximations and included cuspidal Bézier curves among their numerical test cases. From a different perspective, Sakkalis and Farouki \cite{sakkalis1993} characterized classes of algebraically rectifiable polynomial curves, including cuspidal examples for which the arc length can be determined algebraically. These works demonstrate that singular and cuspidal curves arise naturally in both geometric modeling and arc-length computation. They do not, however, address the asymptotic error structure of accumulated chord lengths under uniform sampling near algebraic cusp singularities.

The situation of interest here arises when the curve is continuous and piecewise regular, but its radial derivative becomes unbounded at isolated interior points. More precisely, if near a point $\theta_c$ the radial function exhibits a one-sided Puiseux behavior \cite{wall2004},
\begin{equation*}
r(\theta)-r_c\sim
A^\pm |\theta-\theta_c|^{\alpha^\pm},
\qquad
0<\alpha^\pm<1,
\end{equation*}
then $|r'(\theta)|$ diverges as $\theta\to\theta_c^\pm$, although the corresponding arc-length singularity remains integrable. Classical rectifiability therefore guarantees the existence of the length, but does not by itself determine the asymptotic error of a uniformly sampled polygonal approximation. In particular, the even-power expansion underlying the smooth regular theory cannot be assumed to persist in the presence of such algebraic singularities. Indeed, the local expansion of each chord in powers of the discretization parameter, on which that theory rests, loses its uniformity at the segments closest to the singular point.

From an asymptotic viewpoint, algebraic singularities require tools beyond the classical Euler--Maclaurin expansion. Generalized Euler--Maclaurin formulas for functions with algebraic endpoint behavior have been developed in considerable generality, starting with the classical works of Navot \cite{navot1961} and Lyness and Ninham \cite{lyness1967}. In particular, Sidi \cite{sidi2004, sidi2012} derived expansions for offset sums in the presence of arbitrary algebraic endpoint singularities. Such formulas provide a natural framework for describing the structure of the error generated by the coefficient functions of local chord expansions near a cusp. Their termwise application to the accumulated chord length, however, involves an interchange of limits that is delicate precisely because of the loss of uniformity mentioned above. To the best of our knowledge, the asymptotic error of the accumulated polygonal arc length of piecewise-regular curves with divergent Puiseux cusps, and its implications for extrapolation, have not been analyzed.

The purpose of the present work is to develop an asymptotic framework for the polygonal approximation of arc length in polar coordinates, extending the classical analysis from smooth regular curves to continuous piecewise-regular curves with finitely many divergent Puiseux cusps. The main result is a rigorous determination of the dominant term of the error, with convergence order $p^\star=2-\alpha^\star$ and an explicit constant. Its proof does not rely on termwise summation: it is based on an exact decomposition of each chord into a radial and an angular part, in which the radial contributions of the polygon and of the curve cancel exactly by telescoping, and the constant arises from the chord-minus-arc defects of the cells near the cusp. This result is complemented by a formal description of the effective error spectrum, obtained from the local structure of the chord-expansion coefficients and supported numerically. Together, they provide the foundation for a generalized Richardson–Romberg extrapolation procedure and for refinement criteria accounting for singularity order, local cusp geometry, and radial scaling.

Gielis curves provide a suitable test family for the proposed framework. The superformula introduced by Gielis \cite{gielis2003} generates a broad variety of regular and singular geometries, while restricted subfamilies and their geometric structure have been studied analytically by Matsuura \cite{matsuura2015}. Their parametric flexibility allows the construction of curves with prescribed singularity structures, facilitating the numerical validation of the theoretical predictions.

The remainder of the paper is organized as follows. Section \ref{Sec2} establishes the geometric foundations of the polygonal arc-length approximation and revisits the classical asymptotic result for smooth regular curves. Section \ref{Sec3} extends the asymptotic analysis to piecewise-regular curves with finitely many integrable Puiseux-type cusps: it establishes the dominant term of the error and describes the formal structure of the effective spectrum. Section \ref{Sec4} introduces the numerical foundations of the generalized Richardson–Romberg extrapolation procedure. Section \ref{Sec5} presents the numerical validation of the theoretical predictions using Gielis curves. Finally, Section \ref{Conclusions} summarizes the main conclusions and outlines possible extensions of the proposed framework. Auxiliary results are collected in the Appendix.

\section{Representations of the Polygonal Arc Length}\label{Sec2}

\begin{figure}[h]
\centering
\fbox{\includegraphics[width=0.80\linewidth]{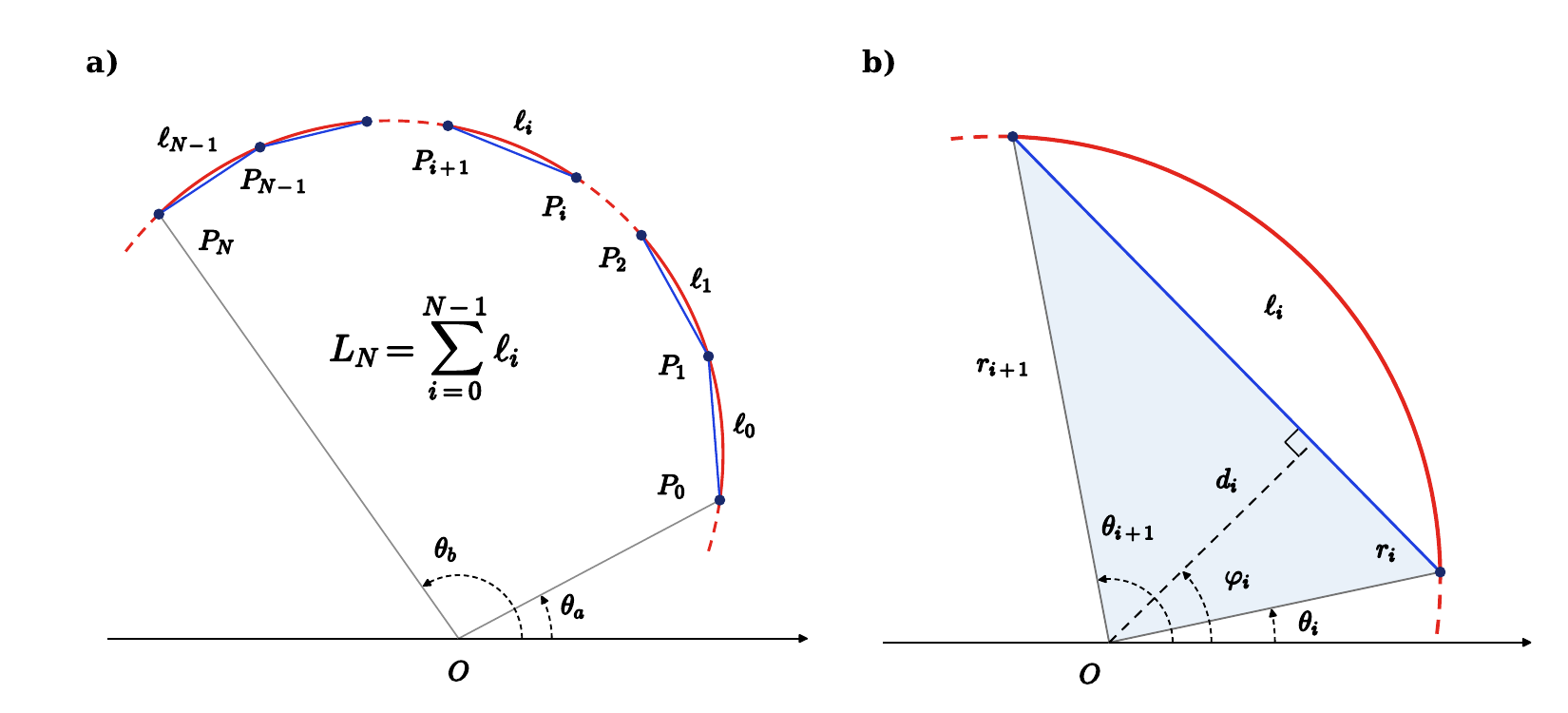}}
\caption{a) Angular partition of a polar curve $r(\theta)$ into $N+1$ nodes
$P_i=(r_i,\theta_i)$, $i=0,\dots,N$, and approximation by $N$ polygonal
segments $\ell_i$, $i=0,\dots,N-1$, whose total length is $L_N$.
b) Geometric construction corresponding to the $i$-th segment $\ell_i$.}
\label{fig:polar-partition}
\end{figure}

Let $\mathscr{C}: r=r(\theta)$, $\theta\in \left[\theta_a, \theta_b\right]$, be a continuous polar curve, and let $\Pi_N=\{\theta_i\}_{i=0}^N$ be the uniform angular partition defined by
\begin{equation*}
\theta_i=\theta_a+i\ h,\quad h=\frac{\theta_b-\theta_a}{N},\quad i=0,\dots, N\ .
\end{equation*}
 Then, assuming that consecutive polar nodes are distinct, the length of the polygonal line induced by $\Pi_N$ is given by
\begin{equation}\label{eq:normal-line}
    L_N=\sum_{i=0}^{N-1}\ell_i\ , \qquad r(\ell_i)=\frac{d_i}{\cos(\theta-\varphi_i)}\ ,
\end{equation}
where $\ell_i$ denotes the length of the $i$-th segment of the polygonal line and $r(\ell_i)$ is the polar normal equation of its supporting line, with $d_i$ the perpendicular distance from the origin to that line and $\varphi_i$ the polar angle of its oriented normal (see Fig.~\ref{fig:polar-partition}).

Now, evaluating (\ref{eq:normal-line}) at the endpoints of the segment, $r_i=r(\theta_i)$ and $r_{i+1}=r(\theta_{i+1})$, gives
\begin{equation}\label{eq6}
\varphi_i=\operatorname{atan2}\left(-r_i \cos\theta_{i}+r_{i+1} \cos\theta_{i+1},\ r_i \sin\theta_{i}-r_{i+1} \sin\theta_{i+1}\right)+\pi
\end{equation}
Here, $\operatorname{atan2}$ denotes the two-argument arctangent function. Unlike the single-variable function $\arctan$, $\operatorname{atan2}$ determines the angle in the appropriate quadrant, with values in $(-\pi,\, \pi]$. Hence, after the shift by $\pi$ in (\ref{eq6}), one has $\varphi_i \in (0, 2\pi]$. For further details, see \cite{olver2010,GradshteynRyzhik2000}.

Next, consider the triangle determined by the origin and the two consecutive nodes -- see Fig.~\ref{fig:polar-partition}(b). Since $h=\theta_{i+1}-\theta_i$, its area can be written as $\mathcal{A}_i=(r_i r_{i+1}\sin h)/2$. Taking the segment of length $\ell_i$ as the base and $d_i$ as the corresponding height, we also have $\mathcal{A}_i=\ell_i d_{i}/2$. Hence, $\ell_i d_{i}=r_i r_{i+1}\sin h$. Then, representation (\ref{eq:normal-line}) can be reformulated as follows
\begin{equation}\label{eq12}
L_N=\sum_{i=0}^{N-1}\ell_i\ ,\qquad \ell_i=2\frac{\bar{r}_i}{\cos(\bar{\theta}_{i}-\varphi_i)} \sin\left(\frac{h}{2}\right),
\end{equation}
where
\begin{equation*}
    \bar{r}_{i}= \frac{r_i+r_{i+1}}{2}\ ,\qquad \bar{\theta}_{i}= \frac{\theta_{i}+\theta_{i+1}}{2} .
\end{equation*}

The polar-normal representation (\ref{eq12}) is well defined for every pair of consecutive nodes, which makes it suitable for algorithmic implementation.

Another well-known equivalent representation, the chord representation,  is obtained by substituting
\begin{equation}\label{CosA-B}
    \cos(\bar{\theta}_{i}-\varphi_i)=\frac{2\ \bar{r}_{i} \sin\left(h/2\right)}{(r_i^2+r_{i+1}^2-2r_ir_{i+1}\cos h)^{1/2}}
\end{equation}
into (\ref{eq12}). Thus, 
\begin{equation}\label{eq:chord-squared}
L_N=\sum_{i=0}^{N-1}\ell_i\ ,\qquad \ell_{i}^2=\left(r_{i+1}-r_i\right)^2+2r_ir_{i+1}\left(1-\cos h\right)\ .
\end{equation}

In the case of a regular curve, this representation is asymptotically consistent with the arc of exact length (\ref{eq:arc-length-integral}). That is, let $\bar{\theta}_{i}$ be the midpoint of the interval $[\theta_i, \theta_{i+1}]$, so that $\theta_i=\bar{\theta}_{i}-h/2$ and $\theta_{i+1}=\bar{\theta}_{i}+h/2$.
Then, as $h\rightarrow 0$,
\begin{equation}\label{eq:r-taylor}
r_i\sim\sum_{n=0}^\infty\frac{r_{\bar{i}}^{(n)}}{n!}\left(-\frac{h}{2}\right)^n\ ,\qquad r_{i+1}\sim\sum_{n=0}^\infty\frac{r_{\bar{i}}^{(n)}}{n!}\left(\frac{h}{2}\right)^n\ ,
\end{equation}
where the notation $f_{\bar{i}}\equiv f(\bar{\theta}_{i})$ has been introduced. 

For our purposes, it is convenient to use (\ref{eq:chord-squared}) since it allows us to separate the radial $r_{i+1}-r_i$ from the angular contribution $1-\cos h$ around the midpoint. Substituting (\ref{eq:r-taylor}) into (\ref{eq:chord-squared}), one identifies a Cauchy product \cite{olver1997, knopp1990} and can solve for $\ell_i$. Therefore, for a regular curve, the segment length admits the asymptotic expansion, uniform in $i$,
\begin{equation}\label{ell}
\ell_i\sim h\sum_{n=0}^{\infty}\Lambda_{n}(\bar{\theta}_{i}) h^{2n},
\end{equation}
where 
\begin{equation}\label{eq:lambda-recurrence}
    \Lambda_{0}(\bar{\theta}_i)=v_{\bar{i}}\ ,\quad \Lambda_{n}(\bar{\theta}_i)=\frac{b_{\bar{i}, n}}{2v_{\bar{i}}}-\frac{1}{2v_{\bar{i}}}\sum_{j=1}^{n-1} \Lambda_{j}(\bar{\theta}_i)\Lambda_{n-j}(\bar{\theta}_i)\ ,\quad n\geq 1\ ,
\end{equation}
with
\begin{equation}\label{bin}
    b_{\bar{i}, n}=\sum_{j=0}^n \frac{r_{\bar{i}}^{(2n+1-2j)}r_{\bar{i}}^{(2j+1)}}{2^{2n}(2n+1-2j)!(2j+1)!}+2\sum_{j=1}^{n+1}\frac{(-1)^{j+1}}{(2j)!} a_{\bar{i}, n+1-j}
\end{equation}
and
\begin{equation}\label{ain}
    a_{\bar{i}, n}=\frac{1}{2^{2n}}\sum_{j=0}^{2n} (-1)^j\frac{r_{\bar{i}}^{(j)}r_{\bar{i}}^{(2n-j)}}{j!(2n-j)!} 
\end{equation}
and the leading coefficient is $b_{\bar{i}, 0}=v_{\bar{i}}^2=r_{\bar{i}}^2+r^{\prime 2}_{\bar{i}}$. The first and second terms in (\ref{bin}) arise from the radial and angular parts of (\ref{eq:chord-squared}), respectively.  In particular, the first nontrivial coefficient is
\begin{equation*}
    \Lambda_{1}(\bar{\theta}_i)=\frac{1}{24}(v_{\bar{i}}^{\prime\prime}-\kappa_{\bar{i}}^2 v_{\bar{i}}^3)\ ,\qquad \kappa_{\bar{i}}=\frac{r_{\bar{i}}^2+2 r_{\bar{i}}^{\prime 2}-r_{\bar{i}} r_{\bar{i}}^{\prime\prime}}{(r_{\bar{i}}^2+r_{\bar{i}}^{\prime 2})^{3/2}}\ ,
\end{equation*}
where $\kappa_{\bar{i}}$ is the curvature of the polar curve. Thus,
\begin{equation*}
    L_N\sim \sum_{n=0}^\infty \left[h\sum_{i=0}^{N-1} \Lambda_{n}(\bar{\theta}_i)\right] h^{2n}\ .
\end{equation*}

Now, if the curve is a regular polar curve, the Euler--Maclaurin formula for midpoint sums \cite{olver1997} can be applied,
\begin{equation*}
    h\sum_{i=0}^{N-1} f({\bar{\theta}_i})\sim \int_{\theta_a}^{\theta_b} f(\theta) d\theta+\sum_{j=1}^\infty\frac{B_{2j}(1/2)}{(2j)!}\left[f^{(2j-1)}(\theta_b)-f^{(2j-1)}(\theta_a)\right] h^{2j} ,
\end{equation*}
where $B_{n}(x)$ denotes the Bernoulli polynomial of degree $n$. Therefore,
\begin{equation}\label{eq:regular-error-expansion}
    L_N-L\sim -\frac{1}{24}D h^2+\sum_{j=2}^\infty \left(\int_{\theta_a}^{\theta_b} \Lambda_j(\theta) d\theta+\sum_{k=1}^j\frac{B_{2k}(1/2)}{(2k)!}\Big[\Lambda_{j-k}^{(2k-1)}(\theta)\Big]_{\theta_a}^{\theta_b} \right)h^{2j},
\end{equation}
with $\displaystyle D\equiv\int_{\theta_a}^{\theta_b}\kappa(\theta)^2 v(\theta)^3 d\theta$. Since $D$ is finite, letting $h\to0$ gives 
\begin{equation}\label{eq:regular-convergence}
   \lim_{h\to 0}(L_N-L)=0\ .
\end{equation}
The expansion (\ref{eq:regular-error-expansion}) in even powers of $h$ is the polar-coordinate form of the result of Floater, Rasmussen and Reif \cite{floater2007}, obtained there for general smooth regular parametric curves.

The derivation of (\ref{eq:regular-error-expansion}) relies on the uniformity of the expansion (\ref{ell}) over the whole interval. Near a point where $|r'|$ diverges, this uniformity is lost: the ratio between consecutive terms of (\ref{ell}) at the segments closest to that point no longer tends to zero with $h$, so that the termwise summation leading to (\ref{eq:regular-error-expansion}) cannot be carried out there.

On the other hand, piecewise-regular curves constitute a broader class of curves, as they allow for isolated singularities while preserving continuity and, under suitable integrability conditions, rectifiability. This class encompasses a wide variety of curves with applications in various fields of science and technology, including certain superellipses \cite{MendezCasar2021, OlayiwolaChoi2023} and Gielis curves \cite{selvi2026, rubio2019}. It is therefore natural to extend the previous analysis to continuous piecewise-regular curves with finitely many integrable cusps.

\section{Asymptotic Analysis in the Presence of Cusps}\label{Sec3}

Since the curve is piecewise regular, we regard it as the union of finitely many regular components separated by the cusp points. For the subsequent asymptotic analysis, the angular discretization must be chosen so that each cusp coincides with a partition node and remains aligned with the partition under successive refinements. We formalize this requirement in the following assumption.

\begin{assumption}[Cusp-aligned binary uniform refinement]\label{assump:cusp-aligned}
Let 
\begin{equation*}
\theta_a<\theta_{c_1}<\theta_{c_2}<\dots <\theta_{c_J}<\theta_{b}\ ,\qquad J\geq 1\ ,
\end{equation*}
be the angular locations of the cusps of the curve. We assume that there exists an initial uniform partition
\begin{equation*}
\Pi_{N_0}=\left\{\theta_{i}
\right\}_{i=0}^{N_0}\ ,
\qquad \theta_{i}=\theta_a+i\ h_0\ ,\qquad
h_0=\frac{\theta_b-\theta_a}{N_0},
\end{equation*}
whose interior nodes contain all the cusps.

The subsequent partitions are assumed to be generated by binary uniform refinement, namely
\begin{equation*}
N_k=2^kN_0,
\qquad
h_k=\frac{h_0}{2^k},
\qquad k=0,1,2,\ldots,
\end{equation*}
so that every cusp remains a node of every refined partition $\Pi_{N_k}$ throughout the Richardson--Romberg refinement process.

\end{assumption}

\begin{definition}[Divergent Puiseux cusp] \label{def:puiseux-cusp}

Let $r: [\theta_a, \theta_b]\rightarrow (0,\infty)$   be continuous, and let 
\begin{equation*}
\theta_a<\theta_{c_1}<\theta_{c_2}<\dots <\theta_{c_J}<\theta_{b}\ ,\quad J\geq 1
\end{equation*}
be a finite set of interior points. Set $r_{c_{\widehat{\jmath}}}=r(\theta_{c_{\widehat{\jmath}}})$ with ${\widehat{\jmath}}=1,\dots, J$ and assume that
$r \in C^\infty([\theta_a,\theta_b]\setminus\{\theta_{c_1},\dots , \theta_{c_J}\})$. We say that $r$ has a divergent Puiseux cusp at $\theta_{c_{\widehat{\jmath}}}$ if there exist nonzero amplitudes $A_{{\widehat{\jmath}}, n}^{\pm}$ and strictly increasing exponents $\alpha_{{\widehat{\jmath}}, n}^\pm$ such that \cite{wall2004}
\begin{equation*}
    A_{{\widehat{\jmath}}, n}^{\pm}\neq 0\ ,\quad 0<\alpha_{{\widehat{\jmath}}, 0}^\pm<1\ ,\quad \alpha_{{\widehat{\jmath}}, n}^\pm<\alpha_{{\widehat{\jmath}}, n+1}^\pm\ ,\quad \alpha_{{\widehat{\jmath}}, n}^\pm\to\infty
\end{equation*}
and
\begin{equation}\label{Puiseux_1}
r(\theta)-r_{c_{{\widehat{\jmath}}}}\sim
   \sum_{n=0}^\infty A_{{\widehat{\jmath}}, n}^\pm|\theta-\theta_{c_{\widehat{\jmath}}}|^{\alpha_{{\widehat{\jmath}}, n}^\pm}\ ,\qquad\theta\to\theta^\pm_{c_{\widehat{\jmath}}}\ ,
\end{equation}
where the expansion is assumed to be termwise differentiable to every finite order required below. Consequently,
\begin{equation}\label{eq:rprime-expansion}
r^\prime(\theta)\sim \pm\sum_{n=0}^\infty A_{{\widehat{\jmath}}, n}^\pm \alpha_{{\widehat{\jmath}}, n}^\pm|\theta-\theta_{c_{\widehat{\jmath}}}|^{\alpha_{{\widehat{\jmath}}, n}^\pm-1},
\end{equation}
and therefore
\begin{equation}\label{eq:rprime-divergence}
|r^\prime(\theta)|\to\infty\qquad\text{as}\qquad \theta\to\theta_{c_{\widehat{\jmath}}}^\pm\ ,\qquad {\widehat{\jmath}}=1,\dots, J\ .
\end{equation}

\end{definition}
When $\operatorname{sgn}A^-_{\widehat{\jmath},0}=\operatorname{sgn}A^+_{\widehat{\jmath},0}$, the curve approaches $\theta_{c_{\widehat{\jmath}}}$ radially from the same side on both branches and the point is a cusp in the geometric sense; when the signs differ, the curve crosses the point with a radial tangent. The analysis below does not depend on this distinction. Although the exponents $\alpha^\pm_{\widehat{\jmath},n}$ are not required to be rational, we keep the term Puiseux for this generalized fractional-power behavior.

We first consider the case of a single cusp located at the $q$-th node, $\theta_c=\theta_q$, before extending the analysis to finitely many cusps. In the single-cusp case, we drop the cusp index ${\widehat{\jmath}}$ and write $r_c$, $A_n^\pm$ and $\alpha_n^\pm$ instead of $r_{c_{{\widehat{\jmath}}}}$, $A_{{\widehat{\jmath}},n}^\pm$ and $\alpha_{{\widehat{\jmath}},n}^\pm$.

The next theorem describes the local structure of the coefficients $\Lambda_n$ of (\ref{ell}) near the cusp. It is not used in the proof of the dominant-order result, Theorem \ref{thm:singlecusp}, which is self-contained, but it identifies the exponents that may appear in the complete error expansion (Remark \ref{rem:effective-spectrum}).

\begin{theorem}[Asymptotic spectrum of the midpoint coefficients]\label{lem:midpoint-spectrum}

Let $r$ satisfy Definition \ref{def:puiseux-cusp} at a divergent Puiseux cusp $\theta_c$. Then, for each fixed $n\ge0$, the coefficient $\Lambda_n$ defined by the recurrence relations (\ref{bin}), (\ref{ain}), and (\ref{eq:lambda-recurrence}) admits, on each side of the cusp, an algebraic asymptotic expansion of the form
\begin{equation}\label{eq:lambda-expansion}
\Lambda_n(\theta)\sim \sum_{u=0}^{\infty}c_{n,u}^\pm |\theta-\theta_c |^{\beta^\pm_{n,u}}\ ,\qquad \theta\rightarrow\theta^\pm_c\ ,
\end{equation} 
where the exponents form a strictly increasing sequence, $\beta^\pm_{n,u}<\beta^\pm_{n,u+1}$, and constitute the spectrum
$\operatorname{Spec}(\Lambda_n)=\{\beta^\pm_{n,u}\}_{u\ge0}$, which satisfies
\begin{equation}\label{eq:lambda-spectrum}
\operatorname{Spec}(\Lambda_n)\subseteq\Biggl\{(2m-1)(1-\alpha_0^\pm)-2n+w(2-\alpha_0^\pm)+2t+\sum_{\sigma\geq 1}g_{\sigma}(\alpha_{\sigma}^\pm-\alpha_0^\pm)\Biggr\}\ ,
\end{equation}
for
\begin{equation}\label{nmptG}
    m, w, t, g_{\sigma}\in \mathbb{N}_0\ ,\qquad \sum_{\sigma\geq 1}g_{\sigma}<\infty\ .
\end{equation}

In particular, taking $w=t=0$ in (\ref{eq:lambda-spectrum}), with $g_\sigma=0$ if $l=0$ and $g_\sigma=\delta_{\sigma l}$ if $l\geq1$, yields the subfamilies
\begin{equation*}
    \beta^\pm_n(m,l)=2m(1-\alpha^\pm_0)-(1-\alpha_{l}^\pm)-2n\ ,\qquad m\in\mathbb{N}_0\ ,\quad l\geq 0\ ,
\end{equation*}
each of which coincides with some $\beta^\pm_{n,u}$ in (\ref{eq:lambda-expansion}). We denote by $c^\pm_n(m,l)$ the contribution of the corresponding subfamily to the coefficient of $|\theta-\theta_c|^{\beta^\pm_n(m,l)}$. Two of these families are distinguished,
\begin{equation}\label{betan0-betan1}
\beta^\pm_n(0,l)=\alpha_{l}^\pm-1-2n,\qquad
\beta^\pm_n(1,0)=1-\alpha_0^\pm-2n,\qquad l\ge0 ,
\end{equation}
whose coefficients are given by
\begin{equation}\label{cn0}
c^\pm_n(0,l)=-\operatorname{sgn}(A_0^\pm)\,
\frac{A_{l}^\pm(-\alpha_{l}^\pm)_{2n+1}}{2^{2n}(2n+1)!},\qquad l\ge0,
\end{equation}
and
\begin{equation*}
c^\pm_0(1,0)=\frac{r_c^2}{2|A_0^\pm|\alpha_0^\pm}\ ,\qquad c^\pm_n(1,0)=-\sum_{k=1}^{n}\frac{(1-\alpha_0^\pm)_{2k}}{2^{2k}(2k+1)!}\,
c^\pm_{n-k}(1,0),\qquad n\ge1 .
\end{equation*}
Here, $(x)_k$ denotes the rising factorial or Pochhammer symbol. 
\end{theorem}

\begin{proof}
Temporarily suppressing the superscript $\pm$, consider first the leading coefficient $\Lambda_0=v$ of the expansion (\ref{ell}). Using the Puiseux expansion of Definition \ref{def:puiseux-cusp} about the cusp, $\Lambda_0$ and its reciprocal $\Lambda_0^{- 1}$ admit the expansion
\begin{equation}\label{eq:lambda_0-U}
    \Lambda_0^{\pm1}(\bar{\theta}_{i})\sim\left(\alpha_0 |A_0|\right)^{\pm1}\, |\bar{\theta}_i-\theta_c|^{\mp(1-\alpha_0)}\sum_{\xi=0}^\infty\binom{\pm1/2}{\xi}U^\xi(\bar{\theta}_{i})\ ,
\end{equation}
where
\begin{equation*}
\begin{aligned}
U(\bar{\theta}_{i})=&\frac{r_c^2}{\alpha_0^2A_0^2}|\bar{\theta}_i-\theta_c|^{2(1-\alpha_0)}+\frac{1}{\alpha_0^2}|\bar{\theta}_i-\theta_c|^{2}+\frac{2r_c}{\alpha_0^2A_0}|\bar{\theta}_i-\theta_c|^{2-\alpha_0}\\
+ &
\frac{1}{\alpha_0^2A_0^2}\sum_{\sigma,\sigma'\geq1}
A_{\sigma}A_{\sigma'}\left(|\bar{\theta}_i-\theta_c|^{2}+\alpha_\sigma\alpha_{\sigma'}\right)
|\bar{\theta}_i-\theta_c|^{
(\alpha_{\sigma}-\alpha_0)+(\alpha_{\sigma'}-\alpha_0)} \\    
+ & \frac{2r_c}{\alpha_0^2A_0^2}\sum_{\sigma\geq1}
A_{\sigma}
|\bar{\theta}_i-\theta_c|^{(2-\alpha_0)+(\alpha_{\sigma}-\alpha_0)}
+\frac{2}{\alpha_0^2A_0}\sum_{\sigma\geq1}
A_{\sigma}
\left(|\bar{\theta}_i-\theta_c|^{2}+\alpha_\sigma\alpha_0\right)|\bar{\theta}_i-\theta_c|^{\alpha_{\sigma}-\alpha_0}\ ,
\end{aligned}
\end{equation*}
with $0<\alpha_0<1$ and $\alpha_{\sigma}>\alpha_0$ for $\sigma\geq1$. Since all the exponents of $U$ are positive, $U\to0$ as $\bar{\theta}_i\to\theta_c$, so the binomial series in (\ref{eq:lambda_0-U}) converge near the cusp.

The set of positive numbers $G=\{2(1-\alpha_0),\ 2-\alpha_0,\ 2\}\cup \{\alpha_{\sigma}-\alpha_0\}_{\sigma\geq1}$ consists of exponents of $U$, and every exponent of $U$ is a combination of elements of $G$ with coefficients in $\mathbb{N}_0$; that is, $G\subseteq\operatorname{Spec}(U)\subseteq\langle G\rangle$, where $\langle G\rangle$ is the additive monoid generated by $G$,
\begin{equation}\label{eq:monoid-G}
\langle G\rangle=
\Biggl\{
2m(1-\alpha_0)
+w(2-\alpha_0)
+2t
+\sum_{\sigma\geq1}g_{\sigma}(\alpha_{\sigma}-\alpha_0)
\Biggr\},\qquad m, w, t, g_{\sigma}\in \mathbb{N}_0\ ,\qquad \sum_{\sigma\geq 1}g_{\sigma}<\infty\ .
\end{equation}
Since $\langle G\rangle$ is closed under addition, the spectrum of each power $U^\xi$ is contained in $\langle G\rangle$. Consequently, (\ref{eq:lambda_0-U}) gives
\begin{equation}\label{eq:lambda_0-Spec}
\operatorname{Spec}(\Lambda_0)\subseteq -(1-\alpha_0)+\langle G\rangle\ ,\qquad \operatorname{Spec}(\Lambda_0^{-1})\subseteq (1-\alpha_0)+\langle G\rangle\ .
\end{equation}

We now show that, for $n\geq 1$, every $\Lambda_n$ has a similar spectral structure by examining the powers appearing in (\ref{eq:lambda-recurrence}). The coefficient $b_{\bar{i}, n}$, given by (\ref{bin}) and (\ref{ain}), is built from derivatives of $r$ which, for the Puiseux expansion (\ref{Puiseux_1}), take the form
\begin{equation*}
    r_{\bar{i}}^{(\nu)}\sim r_c\,\delta_{\nu 0}+[\operatorname{sgn}(\bar{\theta}_i-\theta_c)]^\nu (-1)^\nu\sum_{\sigma\geq0}A_\sigma (-\alpha_\sigma)_\nu\, |\bar{\theta}_i-\theta_c|^{\alpha_\sigma-\nu},
\qquad \nu\in \mathbb{N}_0\ ,\qquad
\bar{\theta}_i\to\theta_c^\pm ,
\end{equation*}
where $\delta_{\nu 0}$ denotes the Kronecker delta. Thus, each factor $r_{\bar{i}}^{(\nu)}$ contributes shifted Puiseux exponents $\alpha_\sigma-\nu$ and, only for $\nu=0$, the constant term $r_c$. For the radial term of $b_{\bar{i}, n}$, which involves $r^{(2n+1-2j)}r^{(2j+1)}$, the resulting exponents are
\begin{equation*}
\left[
\alpha_{\sigma}-(2n+1-2j)\right]+\left[\alpha_{\sigma'}-(2j+1)
\right]=
-2(1-\alpha_0)-2n+(\alpha_{\sigma}-\alpha_0)+(\alpha_{\sigma'}-\alpha_0),  
\end{equation*}
which belong to $-2(1-\alpha_0)-2n+\langle G\rangle$, with $m=w=t=0$ and the $g_\sigma$ determined by the indices $\sigma$ and $\sigma'$.

The angular term of $b_{\bar{i}, n}$ involves $a_{\bar{i},n'}$, with $n'=n+1-j$, given by (\ref{ain}). It is convenient to decompose $a_{\bar{i},n'}$ as
\begin{equation*}
   a_{\bar{i}, 0}=r_{\bar{i}}^2\ ,\qquad a_{\bar{i}, n'}=\frac{1}{2^{2n'}}\left[ \frac{2r_{\bar{i}}\, r_{\bar{i}}^{(2n')}}{(2n')!}+\sum_{j=1}^{2n'-1} (-1)^j\frac{r_{\bar{i}}^{(j)}r_{\bar{i}}^{(2n'-j)}}{j!(2n'-j)!}\right]\ ,\quad n'\geq1 .
\end{equation*}
The exponents of $a_{\bar{i}, 0}$ are $\{0,\ \alpha_\sigma,\ \alpha_\sigma+\alpha_{\sigma'}\}$. Those of the first term of $a_{\bar{i}, n+1-j}$ are $\{\alpha_\sigma-2(n+1-j),\ \alpha_\sigma+\alpha_{\sigma'}-2(n+1-j)\}$, whereas the sum in $a_{\bar{i},n'}$ involves only derivatives of order $\geq1$ and yields only exponents $\alpha_\sigma+\alpha_{\sigma'}-2(n+1-j)$, already produced by the first term. As shown in Table \ref{tab:spec-a}, all these exponents belong to $-2(1-\alpha_0)-2n+\langle G\rangle$. Therefore,
\begin{equation}\label{eq:b-Spec}
\operatorname{Spec}(b_n)
\subseteq-2(1-\alpha_0)-2n+\langle G\rangle\ .
\end{equation}

Returning to the first term of (\ref{eq:lambda-recurrence}), and since the spectrum of a product is contained in the sum of the spectra of its factors,
\begin{equation}\label{eq:b/lambda-Spec}
    \operatorname{Spec}(b_n/\Lambda_0)\subseteq \operatorname{Spec}(\Lambda_0^{-1})+ \operatorname{Spec}(b_n)\subseteq -(1-\alpha_0)-2n+\langle G\rangle \ ,
\end{equation}
where we have used (\ref{eq:lambda_0-Spec}) and the closure of the monoid (\ref{eq:monoid-G}) under addition. Moreover, assuming by induction that $\operatorname{Spec}(\Lambda_{k})\subseteq -(1-\alpha_0)-2k+\langle G\rangle$ for $0\leq k\leq n-1$, which holds for $k=0$ by (\ref{eq:lambda_0-Spec}), the quadratic term of the recurrence (\ref{eq:lambda-recurrence}) satisfies
\begin{equation}\label{eq:lambda-recurrence-Spec}
    \operatorname{Spec}(\Lambda_j\Lambda_{n-j}/\Lambda_0)\subseteq\operatorname{Spec}(\Lambda_0^{-1})+ \operatorname{Spec}(\Lambda_j)+ \operatorname{Spec}(\Lambda_{n-j}) \subseteq -(1-\alpha_0)-2n+\langle G\rangle\ ,
\end{equation}
where $1\leq j, n-j\leq n-1$ and $n\geq 2$. For $n=1$, the quadratic term in (\ref{eq:lambda-recurrence}) is an empty sum.

\begin{table}[htbp]
\centering
\renewcommand{\arraystretch}{1.4}
\caption{Exponents generated by the angular term of $b_n$, with
$\sigma,\sigma'\ge0$. All exponents lie in
$-2(1-\alpha_0)-2n+\langle G\rangle$; unlisted indices vanish, and $g_0$
is not counted since $\alpha_0-\alpha_0=0$. The rows for $a_{\bar{i}, 0}$ coincide
with those for $a_{\bar{i}, n+1-j}$ evaluated at $j=n+1$, except for $0$,
which arises only from $r_c^2$.}
\begin{tabular}{lll}
\toprule
Term & Exponent & Indices \\
\midrule
\multirow{3}{*}{\begin{tabular}[c]{@{}l@{}}$ a_{\bar{i}, 0}$\\ \small($j=n+1$)\end{tabular}}
  & $0$
  & $m=1,\ t=n$ \\
  & $\alpha_\sigma$
  & $w=1,\ t=n,\ g_\sigma=1$ \\
  & $\alpha_\sigma+\alpha_{\sigma'}$
  & $t=n+1,\ g_\sigma+g_{\sigma'}$ \\
\midrule
\multirow{2}{*}{\begin{tabular}[c]{@{}l@{}}$a_{\bar{i}, n+1-j}$\\ \small($1\le j\le n$)\end{tabular}}
  & $\alpha_\sigma-2(n+1-j)$
  & $w=1,\ t=j-1,\ g_\sigma=1$ \\
  & $\alpha_\sigma+\alpha_{\sigma'}-2(n+1-j)$
  & $t=j,\ g_\sigma+g_{\sigma'}$ \\
\bottomrule
\end{tabular}
\label{tab:spec-a}
\end{table}

Finally, since $\Lambda_n$ in (\ref{eq:lambda-recurrence}) is a sum of the preceding terms, and the spectrum of a sum is contained in the union of the spectra of its summands, (\ref{eq:b/lambda-Spec}) and (\ref{eq:lambda-recurrence-Spec}) give
\begin{equation}\label{eq:lambda_n-spec-n>1}
    \operatorname{Spec}(\Lambda_n)\subseteq\operatorname{Spec}(b_n/\Lambda_0)\ \bigcup_{j=1}^{n-1}\operatorname{Spec}(\Lambda_j\Lambda_{n-j}/\Lambda_0) \subseteq -(1-\alpha_0)-2n+\langle G\rangle\ .
\end{equation}
Thus, (\ref{eq:lambda_0-Spec}) for $n=0$ and (\ref{eq:lambda_n-spec-n>1}) for $n\geq 1$ yield the spectrum stated in (\ref{eq:lambda-spectrum})--(\ref{nmptG}).

Since $1-\alpha_0>0$, $\ 2-\alpha_0>0$,
$\ \alpha_{\sigma}-\alpha_0>0$, and
$\alpha_{\sigma}\to\infty$, the generated spectrum is locally finite. After collecting coincident powers and removing those whose total coefficients vanish, the remaining exponents can therefore be arranged increasingly as $\displaystyle\beta_{n,0}<\beta_{n,1}<\beta_{n,2}<\cdots$, which gives the ordered expansion (\ref{eq:lambda-expansion}).

We now identify the two distinguished families. In (\ref{eq:lambda-spectrum}), $\beta_n(0,l)$ corresponds to the tuples $m=w=t=0$, with $g_{\sigma}=\delta_{\sigma l}$ if $l\geq1$ and $g_\sigma=0$ if $l=0$, whereas $\beta_n(1,0)$ corresponds to $m=1$, $w=t=g_{\sigma}=0$. By the analysis of $b_{\bar{i},n}$ above and Table \ref{tab:spec-a}, the tuples with $m=w=t=0$ arise only from the radial term of (\ref{eq:chord-squared}), whereas the tuple $m=1$, $w=t=g_\sigma=0$ arises only from the term $r_c^2$ in the angular part. We therefore determine the corresponding coefficients from a truncated form of the chord representation (\ref{eq:chord-squared}) that retains both contributions exactly.

To this end, write (\ref{eq:chord-squared}) as $\ell_i^2=R_i(1+A_i/R_i)$, with $R_i=(r_{i+1}-r_i)^2$ and $A_i=2r_ir_{i+1}(1-\cos h)$. At leading order, $R_i\sim r_{\bar{i}}^{\prime 2}h^2$ and $A_i\sim r_{\bar{i}}^2h^2$. Since $r_{\bar{i}}\to r_c$ and $r'_{\bar{i}}\sim \alpha_0 A_0 |\bar{\theta}_i-\theta_c|^{\alpha_0-1}$ near the cusp,
\begin{equation*}
\frac{A_i}{R_i}\sim\frac{r_c^2}{\alpha_0^2A_0^2}|\bar{\theta}_i-\theta_c|^{2(1-\alpha_0)}\to0\ ,
\end{equation*}
so that
\begin{equation*}
\ell_i=|r_{i+1}-r_i|\sum_{\xi\geq0}\binom{1/2}{\xi}(A_i/R_i)^\xi\ .
\end{equation*}
Each factor $A_i/R_i$ originates in the angular part and raises the exponent by at least $2(1-\alpha_0)$; hence the terms with $\xi\geq2$ contribute to neither family. Consequently,
\begin{equation}\label{eq:chord-over-h}
    \ell_{i}\simeq |r_{i+1}-r_{i}|+\frac{r_{i+1}r_{i}(1-\cos h)}{|r_{i+1}-r_{i}|}\ ,
\end{equation}
where $\simeq$ denotes equality of the coefficients associated with $\beta_n(0,l)$ and $\beta_n(1,0)$. Expanding the radial term about the cusp gives
\begin{equation}\label{eq:radial-cup}
    |r_{i+1}-r_{i}|\sim h\sum_{n\geq0}\left[\sum_{l\geq0}\left(-\operatorname{sgn}(A_0)\frac{A_{l}(-\alpha_{l})_{2n+1}}{2^{2n}(2n+1)!}\right)|\bar{\theta}_i-\theta_c|^{\alpha_{l}-1-2n}\right] h^{2n}\ .
\end{equation}
The exponents in (\ref{eq:radial-cup}) are precisely $\beta_n(0,l)=\alpha_l-1-2n$, so the part of $\Lambda_n(\bar{\theta}_i)$ with exponents in this family is $\displaystyle\sum_{l\geq0} c_n(0,l)\,|\bar{\theta}_i-\theta_c|^{\beta_n(0,l)}$, and comparison with (\ref{eq:radial-cup}) yields (\ref{cn0}).

We now turn to the second term of (\ref{eq:chord-over-h}). By Table \ref{tab:spec-a}, the tuple $m=1$, $w=t=g_\sigma=0$ arises from the leading angular term, $r_{i+1}r_{i}(1-\cos h)\sim r_c^2 h^2/2$, combined with the $l=0$ part of (\ref{eq:radial-cup}),
\begin{equation*}
   |r_{i+1}-r_{i}|_{l=0}= h\sum_{n\geq0}\alpha_0 |A_0|\frac{(1-\alpha_{0})_{2n}}{2^{2n}(2n+1)!}\, |\bar{\theta}_i-\theta_c|^{(\alpha_0-1)-2n}\, h^{2n}\ .
\end{equation*}
Its reciprocal is
\begin{equation*}
    |r_{i+1}-r_{i}|_{l=0}^{-1}= h^{-1}\sum_{n\geq0} \frac{d_n}{\alpha_0 |A_0|}\, |\bar{\theta}_i-\theta_c|^{(1-\alpha_0)-2n}\, h^{2n}\ ,
\end{equation*}
where
\begin{equation}\label{d0-dn}
  d_0=1\ ,\qquad  d_n=-\sum_{k=1}^n\frac{(1-\alpha_{0})_{2k}}{2^{2k}(2k+1)!}\, d_{n-k}\ ,\qquad n\geq 1\ , 
\end{equation}
and the exponents $(1-\alpha_0)-2n=\beta_n(1,0)$ appear. This inversion is legitimate because, by Assumption \ref{assump:cusp-aligned}, the cusp is a partition node. Excluding the two segments immediately adjacent to the cusp gives $|\bar{\theta}_i-\theta_c|\geq 3h/2$, so that the series being inverted is a small perturbation of unity and its reciprocal converges. Therefore,
\begin{equation*}
   \frac{r_{i+1}r_{i}(1-\cos h)}{|r_{i+1}-r_{i}|}\simeq h\sum_{n\geq0} c_n(1,0)\, |\bar{\theta}_i-\theta_c|^{\beta_n(1,0)}\, h^{2n}\ ,
\end{equation*}
with
\begin{equation*}
    c_n(1,0)=\frac{r_c^2}{2\alpha_0 |A_0|}\,d_n\ ,\qquad n\geq 0\ .
\end{equation*}
By (\ref{d0-dn}), these coefficients satisfy the recurrence for $c_n^\pm(1,0)$ stated in the theorem.

Restoring the superscript $\pm$, the general spectral representation (\ref{eq:lambda-expansion})--(\ref{nmptG}), together with the coefficients of the two distinguished families (\ref{betan0-betan1}), follows. If different generating multi-indices produce the same exponent, their contributions must be combined before the ordered coefficients $c_{n,u}^\pm$ are defined. This completes the proof.
\end{proof}

Under a termwise application of the generalized Euler–Maclaurin formula, the families $\beta_n^\pm(0,l)$ and $\beta_n^\pm(1,0)$ generate contributions of orders $h^{\alpha_l^\pm}$ and $h^{2-\alpha_0^\pm}$; the coefficients (\ref{cn0}) allow the formal expansion of Remark \ref{rem:effective-spectrum} to be compared with the exact cancellation (\ref{eq:P8}) (Lemma \ref{lem:zeta-cancellation}).

\begin{theorem}[Asymptotic error for a single Puiseux cusp]\label{thm:singlecusp}
Let $r$ satisfy Definition \ref{def:puiseux-cusp} with a single divergent Puiseux cusp, $J=1$,
located at $\theta_c\in(\theta_a,\theta_b)$, and let $\{\Pi_{N_k}\}_{k\ge0}$ be
the cusp-aligned binary refinement sequence of Assumption \ref{assump:cusp-aligned}, with $h=h_k$.
Set $\alpha^\star=\max\{\alpha_0^-,\alpha_0^+\}$. Then, as $h\to0$,
\begin{equation*}
L_N-L=\Bigg(\sum_{\substack{\pm\\ \alpha_0^\pm=\alpha^\star}}
\frac{r_c^2}{2|A_0^\pm|}\Bigg)\,C(\alpha^\star)\,h^{2-\alpha^\star}
+o\big(h^{2-\alpha^\star}\big),
\end{equation*}
where, for $0<\alpha<1$,
\begin{equation}\label{eq:Calpha}
C(\alpha)=\sum_{m=0}^{\infty}c_m(\alpha),\qquad
c_m(\alpha)=\frac{1}{(m+1)^{\alpha}-m^{\alpha}}
-\frac{(m+1)^{2-\alpha}-m^{2-\alpha}}{\alpha(2-\alpha)} .
\end{equation}
The series (\ref{eq:Calpha}) converges and $C(\alpha)<0$ for $0<\alpha<1$ (Proposition \ref{prop:C-zeta}). Consequently, the dominant convergence order is $p^\star=2-\alpha^\star$, with $1<p^\star<2$.
\end{theorem}

The sum in parentheses contains one term if $\alpha_0^-\neq\alpha_0^+$ and two
terms if $\alpha_0^-=\alpha_0^+$.

\begin{proof}
Throughout, $h=h_k$, and $h\to0$ means $k\to\infty$ along the refinement sequence of Assumption \ref{assump:cusp-aligned}. We write $a\lesssim b$ if $a\le Kb$ for a constant $K>0$ independent of $h$ and of the cell index $m$, and $a\asymp b$ if $a\lesssim b$ and $b\lesssim a$. The proof proceeds in four steps:
\begin{enumerate}
\item an exact decomposition of each segment and of the speed into a radial part and an angular part;
\item a localization around the cusp;
\item the exact cancellation of the radial part;
\item the asymptotic evaluation of the angular part, which produces $C(\alpha)$.
\end{enumerate}

\medskip\noindent
\emph{Step 1: Exact radial--angular decomposition.}
Write $\Delta r_i=r_{i+1}-r_i$. Since consecutive polar nodes are distinct, $\ell_i>0$. Factoring the difference of squares in the chord
representation (\ref{eq:chord-squared}) gives
\begin{equation}\label{eq:P1}
\ell_i=|\Delta r_i|+\rho_i,\qquad
\rho_i=\frac{2\,r_ir_{i+1}(1-\cos h)}{\ell_i+|\Delta r_i|} .
\end{equation}
This identity holds for every segment, including the two segments incident at the cusp, and it is the exact counterpart of the truncated form (\ref{eq:chord-over-h}). In the same way, from $v^2=r^2+r'^2$,
\begin{equation}\label{eq:P2}
v=|r'|+g,\qquad g=\frac{r^2}{v+|r'|},\qquad \theta\neq\theta_c .
\end{equation}
We call $|\Delta r_i|$ and $|r'|$ the \emph{radial parts}, and $\rho_i$ and $g$
the \emph{angular parts}. By (\ref{eq:rprime-expansion}), $|r'|$ is integrable at $\theta_c$ and
\begin{equation}\label{eq:P3}
g(\theta)=\frac{r_c^2}{2\,\alpha_0^\pm|A_0^\pm|}\,
|\theta-\theta_c|^{1-\alpha_0^\pm}\big(1+o(1)\big),
\qquad \theta\to\theta_c^\pm .
\end{equation}
Thus the singularity of $v$ is carried entirely by its radial part, while the angular part vanishes at the cusp.

\medskip\noindent
\emph{Step 2: Localization.}
By (\ref{Puiseux_1})--(\ref{eq:rprime-expansion}), termwise differentiated up to second order, $r'$ has constant
sign on each side of the cusp near $\theta_c$. Since $h_k\to0$, we may fix a
level $k_0$ such that, with $\delta=h_{k_0}$, we have
$[\theta_c-\delta,\theta_c+\delta]\subset(\theta_a,\theta_b)$, $r$ is strictly monotone on each of $[\theta_c-\delta,\theta_c]$ and $[\theta_c,\theta_c+\delta]$, and, with $x=|\theta-\theta_c|$,
\begin{equation}\label{eq:P4}
|r'(\theta)|\asymp x^{\alpha_0^\pm-1},\qquad
|r''(\theta)|\lesssim x^{\alpha_0^\pm-2},\qquad 0<x\le\delta .
\end{equation}
The quantity $\delta$ is fixed. From now on we take $h\le\delta$, so that $M=\delta/h$ is a positive integer and $\theta_c\pm\delta$ are nodes.

For $m=0,\dots,M-1$, we call $[\theta_c+mh,\theta_c+(m+1)h]$ and $[\theta_c-(m+1)h,\theta_c-mh]$ the right and left \emph{$m$-th cells}, and we denote by $e_m^\pm$ the length of the corresponding polygonal segment minus the length of the arc over that cell:
\begin{equation}\label{eq:P5}
e_m^\pm=\ell_i-\int_{\text{cell}}v\,d\theta\ \le\ 0 .
\end{equation}
Since $\theta_c\pm\delta$ are nodes,
\begin{equation}\label{eq:P6}
L_N-L=E^-+E^++\sum_{m=0}^{M-1}\big(e_m^-+e_m^+\big),
\end{equation}
where $E^-$ and $E^+$ are the polygonal-length errors on $[\theta_a,\theta_c-\delta]$ and $[\theta_c+\delta,\theta_b]$. These intervals do not contain the cusp, so the classical result (\ref{eq:regular-error-expansion}) applies to each of them, and
\begin{equation}\label{eq:P7}
E^\pm=O(h^2)=o\big(h^{2-\alpha^\star}\big).
\end{equation}

\medskip\noindent
\emph{Step 3: Exact cancellation of the radial part.}
Since $r$ is monotone on each cell, $r'$ does not change sign there, and
\begin{equation}\label{eq:P8}
|\Delta r_i|=\Big|\int_{\text{cell}}r'\,d\theta\Big|=\int_{\text{cell}}|r'|\,d\theta
\end{equation}
for every cell; for $m=0$ the integral is improper at $\theta_c$ and converges
by Step~1. Subtracting (\ref{eq:P8}) from (\ref{eq:P5}) and using (\ref{eq:P1})--(\ref{eq:P2}), we obtain
\begin{equation}\label{eq:P9}
e_m^\pm=\rho_i-\int_{\text{cell}}g\,d\theta .
\end{equation}
Summed over the cells, (\ref{eq:P8}) states that the polygon and the curve have exactly the same radial variation $|r(\theta_c\pm\delta)-r_c|$ on each side of the cusp. This accounts at once for the cancellation of all contributions of orders $h^{\alpha_l^\pm}$, $l\ge0$.

\medskip\noindent
\emph{Step 4: Asymptotic evaluation of the angular part.}
We treat the right side, and write $\alpha=\alpha_0^+$, $A=A_0^+$, $x=\theta-\theta_c$, and $c_m=c_m(\alpha)$. We show that
\begin{equation}\label{eq:P10}
\sum_{m=0}^{M-1}e_m^+=\frac{r_c^2}{2|A|}\,C(\alpha)\,h^{2-\alpha}+o\big(h^{2-\alpha}\big).
\end{equation}
Set $\varphi_h(m)=2|A|\,e_m^+/(r_c^2h^{2-\alpha})$ for $m<M$ and $\varphi_h(m)=0$ for $m\ge M$, so that the left-hand side of (\ref{eq:P10}) equals $\displaystyle\frac{r_c^2}{2|A|}h^{2-\alpha}\sum_{m\ge0}\varphi_h(m)$. By Tannery's
theorem (dominated convergence for series), (\ref{eq:P10}) follows from
\begin{equation}\label{eq:P11}
(a)\ \ \lim_{h\to0}\varphi_h(m)=c_m\ \ \text{for each } m\ge0,
\qquad
(b)\ \ |\varphi_h(m)|\lesssim(m+1)^{-1-\alpha}\ \ \text{for all } m\ge0 .
\end{equation}

\smallskip\noindent
\emph{Proof of (a).} Fix $m$. As $h\to0$, the $m$-th cell shrinks to the cusp, so by (\ref{eq:rprime-expansion}), $r'=A\alpha\,x^{\alpha-1}\big(1+o(1)\big)$ uniformly on it.
Integrating over the cell,
$|\Delta r_i|=|A|\,h^{\alpha}\big[(m+1)^{\alpha}-m^{\alpha}\big]\big(1+o(1)\big)$.
Moreover, $r_ir_{i+1}\to r_c^2$, $2(1-\cos h)=h^2\big(1+O(h^2)\big)$, and
$\ell_i/|\Delta r_i|\to1$, since
$\ell_i^2/\Delta r_i^2-1=O(h^{2-2\alpha})$ by (\ref{eq:P1}). Hence
\begin{equation*}
\rho_i=\frac{r_c^2h^{2-\alpha}}{2|A|}\,\frac{1+o(1)}{(m+1)^{\alpha}-m^{\alpha}},
\qquad
\int_{\text{cell}}g\,d\theta=\frac{r_c^2h^{2-\alpha}}{2|A|}\,
\frac{(m+1)^{2-\alpha}-m^{2-\alpha}}{\alpha(2-\alpha)}\big(1+o(1)\big),
\end{equation*}
the second by integrating (\ref{eq:P3}). By (\ref{eq:P9}), $\varphi_h(m)\to c_m$.

\smallskip\noindent
\emph{Proof of (b).} For $m=0$, (\ref{eq:P1}) gives
$\rho_q\lesssim h^2/|\Delta r_q|$, and (\ref{eq:P8}) with (\ref{eq:P4}) gives
$|\Delta r_q|\gtrsim h^{\alpha}$; also $g\le r^2/(2|r'|)\lesssim x^{1-\alpha}$.
Hence $|e_0^+|\lesssim h^{2-\alpha}$ by (\ref{eq:P9}).

For $m\ge1$ we use (\ref{eq:P5}) and Lemma \ref{lem:chordarc}. The curvature of a polar curve is $\kappa=(r^2+2r'^2-rr'')/v^3$; since $v\ge|r'|$ and $x\le\delta$, (\ref{eq:P4}) gives $|\kappa|\lesssim x^{1-2\alpha}$. On the $m$-th cell, $mh\le x\le2mh$, so the arc over it has curvature $\lesssim(mh)^{1-2\alpha}$ and length $\le\int_{\text{cell}}(|r'|+r)\,d\theta\lesssim h(mh)^{\alpha-1}$. Therefore, Lemma~\ref{lem:chordarc} yields
\begin{equation*}
|e_m^+|\lesssim(mh)^{2-4\alpha}\big(h(mh)^{\alpha-1}\big)^3
=h^{2-\alpha}m^{-1-\alpha}.
\end{equation*}
This proves (b), and hence (\ref{eq:P10}).

The left side is treated in the same way, with $\alpha_0^-$
and $A_0^-$. Substituting (\ref{eq:P7}) and (\ref{eq:P10}) into (\ref{eq:P6}), the terms with $\alpha_0^\pm<\alpha^\star$, the remainders
$o(h^{2-\alpha_0^\pm})$ and $O(h^2)$ are all $o(h^{2-\alpha^\star})$, which gives the expansion of Theorem~\ref{thm:singlecusp}. Since $C(\alpha^\star)<0$ by Proposition \ref{prop:C-zeta}, the leading coefficient does not vanish, and $p^\star=2-\alpha^\star$ is the dominant convergence order.
\end{proof}

\begin{remark}[Cusps at the endpoints of closed curves]\label{rem:endpointcusp}
Suppose that $r$ is $\Theta$-periodic with $\theta_b-\theta_a=\Theta$, and that
the cusp lies at $\theta_c=\theta_a\equiv\theta_b$, as happens for the Gielis curves of Section \ref{Section: Gielis} at $\vartheta_0=0$. Both $L$ and $L_N$ are invariant under
the shift of the parametrization interval
$[\theta_a,\theta_b]\mapsto[\theta_a-jh_0,\ \theta_b-jh_0]$, $j\in\mathbb N$,
$j<N_0$. This shift maps every partition $\Pi_{N_k}$ onto a partition of the
same kind. After the shift, the cusp is an interior node, and
Theorem~\ref{thm:singlecusp} applies. Its one-sided data are the branch
$\theta\to\theta_a^+$ for the sign $+$ and the branch $\theta\to\theta_b^-$ for
the sign $-$.
\end{remark}

\begin{remark}[Effective polygonal-error spectrum]\label{rem:effective-spectrum} Theorem \ref{thm:singlecusp} determines the dominant term of $L_N-L$. The structure of the subsequent terms can be anticipated from Theorem \ref{lem:midpoint-spectrum} as follows. Let $f$ be smooth on $(\theta_c,\theta_b]$ and satisfy $f(\theta)\sim\displaystyle\sum_{u\ge0}c_u(\theta-\theta_c)^{\beta_u}$ as $\theta\to\theta_c^+$. Since the midpoints $\bar\theta_i$, $i\ge q+1$, lie at distances $(k+\tfrac12)h$, $k\ge1$, from the cusp, the generalized Euler–Maclaurin formula of Sidi \cite{sidi2012} gives
\begin{equation*}
    h\sum_{i=q+1}^{N-1} f({\bar{\theta}_i})\sim \int_{\theta_q}^{\theta_b} f(\theta) d\theta+\sum_{u\geq 0} c_{u}\ \zeta\left(-\beta_{u},3/2\right)\  h^{\beta_{u}+1}+
    \sum_{j\geq 1}\frac{B_{2j}(1/2)}{(2j)!} f^{(2j-1)}(\theta_b) h^{2j} ,
\end{equation*}
where $\zeta(s,a)$ denotes the Hurwitz zeta function, analytically continued in its first argument \cite{olver2010}, the integral is understood as a Hadamard finite part when some $\beta_u<-1$, and we assume $\beta_u\neq-1$; the exceptional case is discussed in Remark \ref{rem:resonance}. The sum over $i\le q-2$ is treated in the same way. Thus, through the factor $h^{2n}$ in (\ref{ell}), each exponent $\beta$ of $\Lambda_n$ contributes a power $h^{2n+\beta+1}$, while the regular endpoints contribute even powers of $h$. Summing formally over $n$, and adding the expansions of the two cusp-adjacent segments $\ell_{q-1}$ and $\ell_q$, we find by (\ref{eq:lambda-spectrum}) that the singular exponents generated on either side of the cusp have the form $\alpha_0^\pm+2m(1-\alpha_0^\pm)+w(2-\alpha_0^\pm)+2t+\sum_{\sigma\ge1}g_\sigma(\alpha_\sigma^\pm-\alpha_0^\pm)$, with $m,w,t,g_\sigma\in\mathbb N_0$ and $\sum_{\sigma\ge1}g_\sigma<\infty$.

Writing $\ell_i=\displaystyle |r_{i+1}-r_i|\sum_{\xi\ge0}\binom{1/2}{\xi}(A_i/R_i)^\xi$, as in the proof of Theorem \ref{lem:midpoint-spectrum}, the term $\xi=0$ is the radial increment. Its contributions are those with $m=w=t=0$, and they cancel identically by (\ref{eq:P8}), whose sum over the cells telescopes, for both the polygon and the curve, to the radial variation $|r(\theta_c\pm\delta)-r_c|$. Every other term contains at least one factor $A_i/R_i$, whose exponents lie in $\{2(1-\alpha_0),2-\alpha_0,2\}+\langle G\rangle$, so that the remaining contributions satisfy $m+w+t\ge1$. This leads to the inclusion
\begin{equation}\label{eq:effective-spectrum}
\operatorname{Spec}(L_N-L)\subseteq{} 2\mathbb{N}\ \cup\left\{\alpha_0^\pm+2m(1-\alpha_0^\pm)+w(2-\alpha_0^\pm)+2t+\sum_{\sigma\geq 1}g_{\sigma}(\alpha_{\sigma}^\pm-\alpha_0^\pm)\ :\ m+w+t\geq1\right\}\ .
\end{equation}

The smallest singular exponent in (\ref{eq:effective-spectrum}) is $2-\alpha_0^\pm$, obtained for $m=1$, $w=t=0$ and $g_\sigma=0$. Theorem \ref{thm:singlecusp} establishes rigorously that this term is present, with strictly negative coefficient. For the higher exponents, (\ref{eq:effective-spectrum}) rests on the termwise application of the generalized Euler–Maclaurin formula, which involves interchanging the limit $h\to0$ with the summation over $n$; we do not justify this interchange here, and (\ref{eq:effective-spectrum}) should be regarded as a formal result. At the first order, the formal expansion can be compared with the exact identity (\ref{eq:P8}): it reproduces the cancellation of the terms of orders $h^{\alpha_l^\pm}$ (Lemma \ref{lem:zeta-cancellation}). The validity of (\ref{eq:effective-spectrum}) is strongly supported by the numerical experiments of Section \ref{Sec5}, in which the generalized Richardson–Romberg extrapolation based on (\ref{eq:effective-spectrum}) reproduces the reference lengths to within $6\times10^{-11}$. In the absence of divergent Puiseux cusps, only the regular even-power spectrum $2\mathbb N$ remains.

After collecting coincident powers and removing vanishing coefficients, the effective exponents may be arranged increasingly as $p_1<p_2<p_3<\cdots$, which provides the ordered asymptotic sequence used in the generalized Richardson–Romberg extrapolation developed below.
\end{remark}

The preceding single-cusp analysis extends naturally to curves with finitely many divergent Puiseux cusps, since the corresponding singular contributions are local and additive.

\begin{corollary}[Extension to finitely many Puiseux cusps] \label{Corollary 3.7} Let $r$ satisfy Definition \ref{def:puiseux-cusp} with $J\ge1$ divergent Puiseux cusps located at $\theta_{c_1}<\theta_{c_2}<\dots <\theta_{c_J}$, and let $\{\Pi_{N_k}\}_{k\ge0}$ be the cusp-aligned binary refinement sequence of Assumption \ref{assump:cusp-aligned}. For each cusp $\theta_{c_{\widehat{\jmath}}}$, let $r_{c_{\widehat{\jmath}}}=r(\theta_{c_{\widehat{\jmath}}})\ $, and denote its one-sided leading Puiseux amplitudes and exponents by $A^{\pm}_{{\widehat{\jmath}},0}$ and $\alpha^\pm_{{\widehat{\jmath}}, 0}$. Set
\begin{equation}\label{eq:alpha-star}
    \alpha^\star=\max_{1\le {\widehat{\jmath}}\le J}\{\alpha_{\widehat{\jmath}, 0}^-,\alpha_{\widehat{\jmath}, 0}^+\}\ ,\qquad  D_c=\sum_{\substack{1\le {\widehat{\jmath}}\le J\\ \alpha_{\widehat{\jmath}, 0}^-=\alpha^\star}}    \frac{r^2_{c_{\widehat{\jmath}}}}{|A_{\widehat{\jmath}, 0}^-|}+\sum_{\substack{1\le {\widehat{\jmath}}\le J\\ \alpha_{\widehat{\jmath}, 0}^+=\alpha^\star}}    \frac{r^2_{c_{\widehat{\jmath}}}}{|A_{\widehat{\jmath}, 0}^+|} .
\end{equation}
Then, as $h\to0$,
\begin{equation}\label{LN-L-Puiseux}
L_N-L=\frac{C(\alpha^\star)}{2}\,D_c\,h^{2-\alpha^\star}+o\big(h^{2-\alpha^\star}\big),
\end{equation}
where $C(\alpha)$ is given by (\ref{eq:Calpha}). Since $C(\alpha^\star)<0$ and $D_c>0$, the dominant convergence order is $p^\star=2-\alpha^\star$, with $1<p^\star<2$.
\end{corollary}

\begin{figure}[h]
\centering
\fbox{\includegraphics[width=0.65\linewidth]{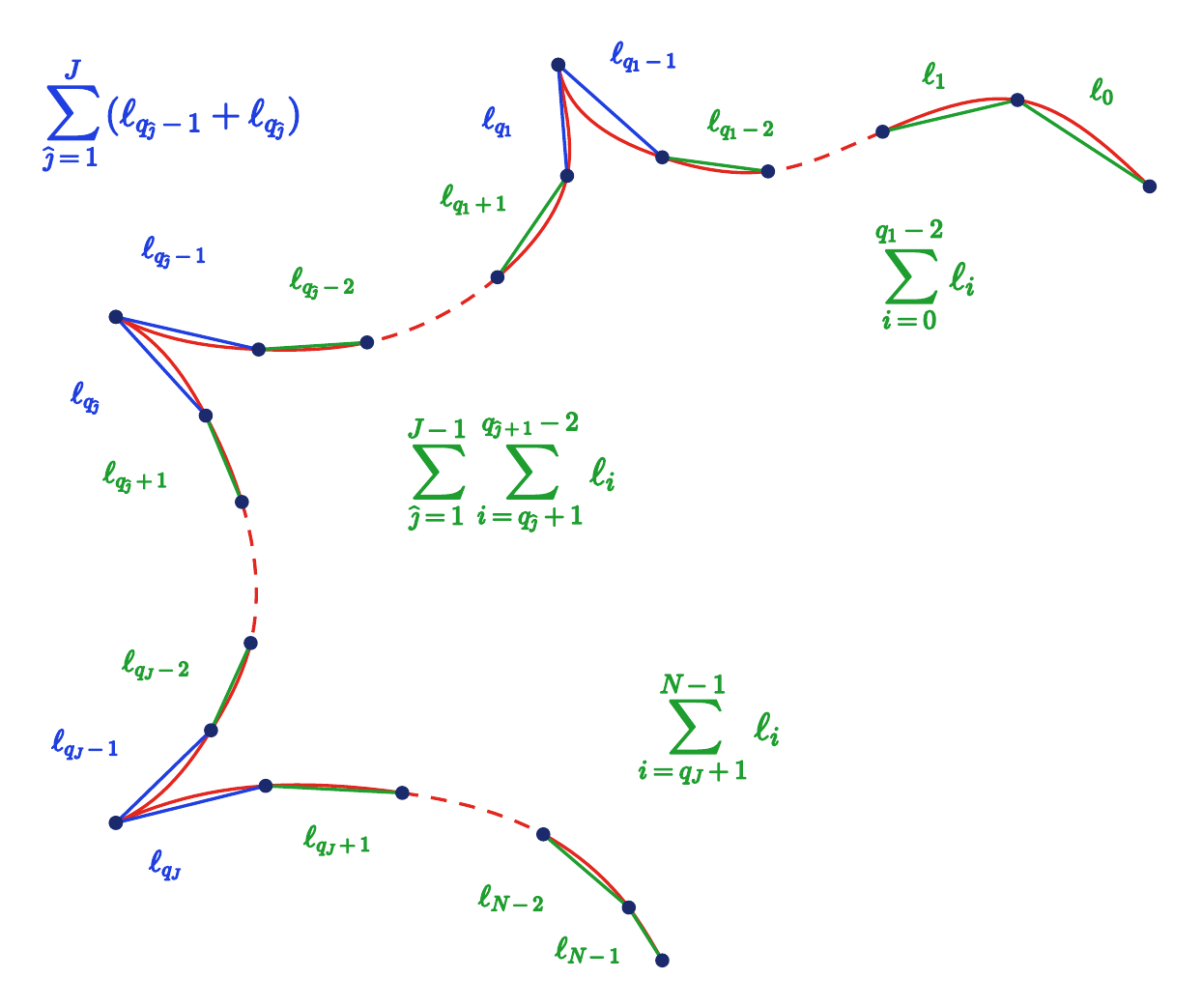}}
\caption{Polygonal decomposition of a polar curve with $J$ cusps aligned with the partition. For each cusp $\theta_{c_{\widehat{\jmath}}}=\theta_{q_{\widehat{\jmath}}}$, the two cusp-adjacent segments $\ell_{q_{\widehat{\jmath}}-1}$ and $\ell_{q_{\widehat{\jmath}}}$ are shown in blue, whereas the polygonal segments associated with the $J+1$ smooth components are indicated in green. The dashed red curve represents the underlying polar curve.}\label{fig:cusp-decomposition}
\end{figure}

\begin{proof}
 Choose $\delta=h_{k_0}$ so small that the intervals $[\theta_{c_{\widehat{\jmath}}}-\delta,\theta_{c_{\widehat{\jmath}}}+\delta]$ are pairwise disjoint, are contained in $(\theta_a,\theta_b)$, and satisfy the conditions of Step 2 of the proof of Theorem \ref{thm:singlecusp} at each cusp (see Fig. \ref{fig:cusp-decomposition}). The polygonal-length error then splits into the cell sums of Step 4 around each cusp, plus the error on the complement of these intervals. The complement is a finite union of closed intervals that contain no cusp and whose endpoints are nodes, so its error is $O(h^2)$ by (\ref{eq:regular-error-expansion}). By (\ref{eq:P10}), applied to each cusp and each side, the cell sums equal $(\displaystyle{r^2_{c_{\widehat{\jmath}}}}/{2|A^\pm_{\widehat{\jmath}, 0}|})C(\alpha^\pm_{\widehat{\jmath}, 0})\,h^{2-\alpha^\pm_{\widehat{\jmath}, 0}}+o\big(h^{2-\alpha^\pm_{\widehat{\jmath},0}}\big)$. The terms with $\alpha^\pm_{\widehat{\jmath}, 0}<\alpha^\star$, all remainders, and $O(h^2)$ are $o(h^{2-\alpha^\star})$, which gives (\ref{LN-L-Puiseux}).
\end{proof}

\subsection{Refinement Estimates and Asymptotic Comparison}

\begin{corollary}[Relative error and refinement level]\label{cor:cusp-refinement}
Under the hypotheses of Corollary \ref{Corollary 3.7}, let $\alpha^\star$ and $D_c$ be as in (\ref{eq:alpha-star}). Then, as $h\to 0$, the relative error satisfies
\begin{equation}\label{eq:cusp-relative-error}
    \frac{|L-L_N|}{L}\sim \frac{|C(\alpha^\star)|}{2}\frac{D_c}{L}h^{p^\star},
\end{equation}
and the dominant convergence order is
\begin{equation*}
    p^\star=2-\alpha^\star\ ,\qquad 1<p^\star<2\ .
\end{equation*}
For the binary refinement sequence $h_k=h_0/2^k$, the refinement level predicted by the dominant asymptotic term for a prescribed relative tolerance $\tau>0$ is
\begin{equation*}
    k_{\tau}=\max\left\{0,\ \left\lceil\frac{1}{p^\star}\log_2\left(|C(\alpha^\star)|\frac{h_0^{p^\star}}{2\tau}\frac{D_c}{L}\right)\right\rceil\right\} \ .
\end{equation*}
\end{corollary}

\begin{proof}
By (\ref{LN-L-Puiseux}), $L_N-L=({C(\alpha^\star)}/{2})\,D_c\,h^{p^\star}+o\big(h^{p^\star}\big)$. Since
$C(\alpha^\star)<0$ by Proposition~\ref{prop:C-zeta},
$D_c>0$ and $L>0$, taking absolute values and dividing
by $L$ yields (\ref{eq:cusp-relative-error}).

Finally, substituting $h_k=h_0/2^k$ into the dominant relative-error term gives
\begin{equation*}
    \tau\sim \frac{|C(\alpha^\star)|}{2} \frac{D_c}{L}\  h_0^{p^\star}2^{-k_\tau p^\star}\ .
\end{equation*}
Solving this relation for $k_{\tau}$ gives the stated leading-order estimate. Since the actual refinement level must be a nonnegative integer, the corresponding predicted minimum level is obtained by taking the ceiling and the maximum with $0$, as stated.
\end{proof}

\begin{corollary}[Comparison of refinement levels and scale invariance]\label{cor:cusp-comparison}

Let $\mathscr{C}_1$ and $\mathscr{C}_2$ be two polar curves satisfying the hypotheses of Corollary \ref{cor:cusp-refinement} and suppose that they have the same dominant Puiseux exponent, $\alpha_1^\star=\alpha_2^\star=\alpha^\star$, so that both curves have the same dominant convergence order $p^\star=2-\alpha^\star$.

Assume further that both refinement sequences start from the same initial step size $h_0$ and the same initial number of segments $N_0$, and that the same relative tolerance $\tau > 0$ is prescribed. Let $D_{c,1}$ and $D_{c,2}$ denote the corresponding dominant cusp coefficients, and let $L_1$ and $L_2$ be the respective arc lengths. Then, to leading asymptotic order,
\begin{equation}\label{eq:cusp-level-difference}
  k_{\tau,1}-k_{\tau,2}\sim \frac{1}{p^\star} \log_2\frac{D_{c,1}/L_1}{D_{c,2}/L_2} 
\end{equation}
and
\begin{equation}\label{eq:cusp-segment-ratio}
   \frac{N_{k_{\tau,1}}}{N_{k_{\tau,2}}}\sim \left(\frac{D_{c,1}/L_1}{D_{c,2}/ L_2}\right)^{1/p^\star} \ .
\end{equation}
In particular, if $D_{c,1}/L_1>D_{c,2}/L_2$, then, at leading asymptotic order, $\mathscr{C}_1$ requires a larger refinement level and a larger number of segments than $\mathscr{C}_2$. Thus, within the class of curves sharing the same dominant Puiseux exponent $\alpha^\star$, the normalized quantity $D_c/L$ characterizes the leading-order refinement requirement.

Moreover, suppose that the two curves are related by a radial homothety, $r_2=\rho\, r_1$ with $\rho>0$. Then $D_{c,2}/L_2=D_{c,1}/L_1$. Consequently, $k_{\tau,1}-k_{\tau,2}\sim 0$ and $N_{k_{\tau,1}}/N_{k_{\tau,2}}\sim 1$. Hence, the leading-order refinement requirement is invariant under radial scaling.
\end{corollary}

\begin{proof}
By Corollary \ref{cor:cusp-refinement}, since both curves have the same dominant Puiseux exponent $\alpha^\star$, they also have the same dominant convergence order $p^\star=2-\alpha^\star$. Their leading-order refinement estimates are therefore
\begin{equation*}
    k_{\tau, j}\sim \frac{1}{p^\star}\log_2\left(|C(\alpha^\star)|\frac{h_0^{p^\star}}{2\tau}\frac{D_{c, j}}{L_j}\right) \ ,\qquad j=1,2\ .
\end{equation*}
Subtracting these expressions, the common terms involving $h_0$, $\tau$, $C(\alpha^\star)$ and $p^\star$ cancel, yielding (\ref{eq:cusp-level-difference}).

Now, since binary refinement gives  $N_{k_{\tau, j}}=N_0 2^{k_{\tau,j}}$ and both curves have the same $N_0$, 
\begin{equation*}
    \frac{N_{k_{\tau, 1}}}{N_{k_{\tau, 2}}}=2^{k_{\tau, 1}-k_{\tau, 2}}\sim \left(\frac{D_{c,1}/L_1}{D_{c,2}/ L_2}\right)^{1/p^\star} \ ,
\end{equation*}
proving (\ref{eq:cusp-segment-ratio}).

Finally, under the radial homothety $r_2= \rho r_1$, the Puiseux exponents, and hence the set of dominant branches, remain unchanged, whereas the cusp radii and the leading amplitudes of $\mathscr{C}_1$ are multiplied by $\rho$, that is, $r_{c_{\widehat{\jmath}}}\mapsto \rho\, r_{c_{\widehat{\jmath}}}$ and $A_{{\widehat{\jmath}}, 0}^\pm\mapsto\rho\, A_{{\widehat{\jmath}}, 0}^\pm$. Therefore, $D_{c,2}=\rho D_{c,1}$. Since arc length also scales linearly, $L_2=\rho L_1$, it follows that $D_{c,2}/L_2=D_{c,1}/L_1$. Substitution into (\ref{eq:cusp-level-difference}) and (\ref{eq:cusp-segment-ratio}) gives
\begin{equation*}
    k_{\tau, 1}-k_{\tau, 2}\sim 0\ ,\qquad \frac{N_{k_{\tau, 1}}}{N_{k_{\tau, 2}}}\sim 1\ ,
\end{equation*}
completing the proof.
\end{proof}

\begin{remark}[Comparison for different dominant singularity orders]\label{rem:different-orders}

When $\alpha^\star_1\neq\alpha^\star_2$, and under the same assumptions on $h_0$, $N_0$ and $\tau$ as in Corollary~\ref{cor:cusp-comparison}, the normalized quantities $D_{c,1}/L_1$ and $D_{c,2}/L_2$ alone are insufficient to compare the leading-order refinement requirements of the two curves. Indeed,
\begin{equation}\label{k1-k2-tau}
    k_{\tau, 1}-k_{\tau, 2}\sim\log_2\frac{\chi_{1}^{1/p^\star_1}}{\chi_{2}^{1/p^\star_2}}+\left(\frac{1}{p^\star_1}-\frac{ 1}{p^\star_2} \right)\log_2\frac{1}{\tau}\ ,\qquad 0<\tau <1\ ,
\end{equation}
where $\chi_j$ denotes the leading relative-error coefficient
\begin{equation*}
    \chi_j=\frac{|C(\alpha_j^\star)|}{2}\frac{D_{c,j}}{L_j}\ ,\qquad j=1,2\ .
\end{equation*}
Thus, when the dominant orders differ, the comparison depends simultaneously on $p_1^\star$, $p_2^\star$, $\chi_1$, $\chi_2$, and the prescribed tolerance $\tau$. In particular, the influence of the convergence orders becomes increasingly significant as $\tau\to0^+$.

Consider, in particular, the competing regime $p^\star_1>p^\star_2$ and $\chi_1>\chi_2$. Curve $\mathscr C_1$ has the larger leading error coefficient but also the higher convergence order. Equation (\ref{k1-k2-tau}) then yields the critical tolerance
\begin{equation*}
\tau_c=\left(\frac{\chi_1^{p^\star_2}}{\chi_2^{p^\star_1}}\right)^{1/(p^\star_2-p^\star_1)}\ .
\end{equation*}
Whenever $0<\tau_c<1$, the leading-order refinement hierarchy changes at this threshold
\begin{equation*}
    k_{\tau, 1}-k_{\tau, 2}>0\ , \qquad \tau>\tau_c\ ,
\end{equation*}
whereas
\begin{equation*}
    k_{\tau, 1}-k_{\tau, 2}<0\ , \qquad 0<\tau<\tau_c\ .
\end{equation*}
Thus, at moderate tolerances the larger coefficient $\chi_1$ may dominate the comparison, whereas for sufficiently stringent tolerances the smaller convergence order $p_2^\star$ becomes decisive.

If $p^\star_1=p^\star_2=p^\star$ the tolerance-dependent term in (\ref{k1-k2-tau}) vanishes and
\begin{equation*}
  k_{\tau, 1}-k_{\tau, 2}\sim \frac{1}{p^\star} \log_2\frac{\chi_{1}}{\chi_{2}} 
\end{equation*}
independently of $\tau$. This recovers the comparison established in Corollary \ref{cor:cusp-comparison}.
\end{remark}

\section{Numerical Preliminaries}
\label{Sec4}

\subsection{Generalized Richardson--Romberg Extrapolation}
\label{subsec:asymptotic-hierarchy}

For the cusp-aligned partitions of Assumption \ref{assump:cusp-aligned}, the results of \cite{floater2007} in the regular case, and Theorem \ref{thm:singlecusp}, Corollary \ref{Corollary 3.7} and Remark \ref{rem:effective-spectrum} in the presence of cusps, lead, after collecting coincident powers and discarding vanishing contributions, to the effective expansion
\begin{equation}\label{eq:LN-general-expansion}
    L_N\sim L+\sum_{n=1}^\infty \gamma_n h^{p_n}\ ,\qquad 0<p_1<p_2<\dots\ .
\end{equation}
The leading exponent is established rigorously, $p_1=2$ in the regular case and $p_1=p^\star=2-\alpha^\star$ in the presence of cusps, whereas the higher exponents are those given by the formal inclusion (\ref{eq:effective-spectrum}).

Consider the binary refinement sequence of Assumption \ref{assump:cusp-aligned}, with $N_k=2^kN_0$ and $h_k=h_0/2^k$. Convergence is accelerated by the generalized RR recurrence  \cite{sidi2003},
\begin{equation}\label{RR-g}
    L(k,j) = \frac{ 2^{p_j}L(k,j-1)-L(k-1,j-1) }{ 2^{p_j}-1 }, \qquad 1\le j\le k\ ,
\end{equation}
with initial values obtained from the polar representation (\ref{eq12}),
\begin{equation}\label{eq51}
L(k,0)=L_{N_k}=\sum_{i=0}^{N_k-1}\ell_{i,k}\ ,\qquad \ell_{i,k}=2\frac{\bar{r}_i}{\cos(\bar{\theta}_{i}-\varphi_i)} \sin\left(\frac{h_k}{2}\right).
\end{equation}

In the absence of logarithmic terms, after $j$ extrapolation steps,
\begin{equation*}
   L(k,j)
   \sim L+\sum_{m=j+1}^\infty \gamma_m \prod_{i=1}^{j}\left(\frac{2^{p_i}-2^{p_m}}{2^{p_i}-1}\right) h_k^{p_m}\ ,
\end{equation*}
so that the first $j$ error contributions, proportional to $h_k^{p_1},\dots, h_k^{p_j}$, are successively eliminated. The extrapolation terminates when
\begin{equation}\label{ea-absolute}
e_a=
\left|L(k,k)-L(k-1,k-1)\right|\leq e_s\ ,
\end{equation}
where $e_s>0$ is a prescribed tolerance. The choice of exponents affects the extrapolation asymmetrically. An exponent in the sequence whose coefficient vanishes leads only to a harmless additional step, whereas an exponent present in the expansion but missing from the sequence would make the extrapolated values stagnate at that order. The accuracy attained in Section \ref{Sec5} therefore also provides an indirect check of the inclusion (\ref{eq:effective-spectrum}). The refinement estimates of Corollary \ref{cor:cusp-refinement} provide additional information on the required refinement level $k_{\tau}$ and the corresponding number of segments $N_{k_\tau}$.

\begin{remark}[Resonant logarithmic terms]\label{rem:resonance}
When a singular exponent in (\ref{eq:effective-spectrum}) coincides with an even integer $2n$, the corresponding coefficient $\Lambda_n$ may contain a term proportional to $|\theta-\theta_c|^{-1}$, yielding a logarithmic contribution through the generalized Euler–Maclaurin formula. Consequently,
\begin{equation*}
    L_N\sim L+\sum_{j:\,p_j\notin 2\mathbb{N}}\gamma_j h^{p_j}+\sum_{n\geq 1}\left(\gamma_{n,0}+\epsilon_n\,\gamma_{n,1}\log h\right)h^{2n}\ ,
\end{equation*}
where $\epsilon_n=1$ in the resonant case and $0$ otherwise. Along the binary refinement sequence, each resonant contribution takes the form $\displaystyle \left(\gamma_{n,0}+\gamma_{n,1}k\right)2^{-2nk}$. Two successive applications of (\ref{RR-g}) with $p=2n$ eliminate this contribution. Accordingly, each even exponent of the effective spectrum is used twice in the numerical computations below; the repeated step is harmless if the logarithmic coefficient vanishes.

\end{remark}

\subsection{Gielis Curves as Test Problems}\label{Section: Gielis}

We consider the Gielis curves \cite{gielis2003}, a seven-parameter family of test curves defined by
\begin{equation}\label{Gielis-Eq}
   r(\theta)= \left[\left|\frac{\cos(m\theta/4)}{a}\right|^{s_1}+\left|\frac{\sin(\lambda m\theta/4)}{b}\right|^{s_2}\right]^{-1/q}\ ,
\end{equation}
where $a, b>0$, $q\neq 0$, $s_1, s_2>0$, $m>0$ and $\lambda>0$ are geometric parameters with distinct roles in shaping the curve. The parameters $a$ and $b$ determine the radial scales and anisotropy, whereas $q$ controls the overall radial deformation. The parameters $m$ and $\lambda$ govern the angular structure and repetition of the characteristic directions, 
\begin{equation}\label{eq:characteristic-directions}
\vartheta_\nu=
\begin{cases}
\displaystyle
\frac{2\pi}{m}\,\nu, & \cos(m\theta/4)=0\ ,\qquad
\nu\quad\text{odd}\ ,\\[4mm]
\displaystyle
\frac{2\pi}{\lambda m}\,\nu, & \sin(\lambda m\theta/4)=0\ ,
\qquad
\nu\quad\text{even}\ .
\end{cases}
\end{equation}
The exponents $s_1$ and $s_2$ determine the local regularity at the directions (\ref{eq:characteristic-directions}). In particular, $0<s_i<1$ produces a divergent radial derivative and $s_i=1$ yields an ordinary corner. For $s_i>1$ the radial derivative remains bounded, but $r$ is $C^\infty$ at these directions only when $s_i$ is an even integer; for other values of $s_i>1$ the term $|\theta-\vartheta_\nu|^{s_i}$ still limits the smoothness of $r$ and may introduce additional fractional powers into the error expansion.

\begin{remark}
For $\lambda=1$, $m=4$ and $s_1=s_2=q=s$, Eq.~(\ref{Gielis-Eq}) reduces to the three-parameter Lam\'e family \cite{Lame1818, montilla2026, rodriguez2026}. The subfamily $\lambda=1$ and $s_1=s_2=s$ with $a=b$ was extensively studied by Matsuura \cite{matsuura2015}.
\end{remark}

For the closed curves considered in this section, we write the angular parameters in irreducible rational form,
\begin{equation*}
m=\frac{\mu_1}{\mu_2},
\qquad
\lambda=\frac{\eta_1}{\eta_2},
\end{equation*}
where $\mu_1,\mu_2,\eta_2\in\mathbb{N}$ and $\eta_1\in 2\mathbb{N}_0+1$ with $\gcd(\mu_1,\mu_2)=\gcd(\eta_1,\eta_2)=1$. The condition that $\eta_1$ be odd prevents the simultaneous vanishing of the two trigonometric factors in (\ref{Gielis-Eq}) and ensures that the singular directions considered here correspond to finite-radius points compatible with the Puiseux structure introduced in Section \ref{Sec3}.

The angular interval required to describe a closed curve depends on the symmetry of the family. When $a=b$, $s_1=s_2$ and
$\lambda=1$, the two trigonometric factors in (\ref{Gielis-Eq}) are interchanged under the shift $\theta\mapsto\theta-2\pi/m$. This additional symmetry reduces the fundamental period of $r(\theta)$ by a factor of two when $\mu_1$ is odd. If $\mu_1$ is even, $\gcd(\mu_1,2)=2$, and the general expression already coincides with the reduced value. Consequently,
\begin{equation}\label{Gielis-Closure-1}
\Theta=
2\pi\mu_2\ ,\qquad \text{if}\qquad a=b,\ s_1=s_2,\ \lambda=1\ ,
\end{equation}
whereas in all other cases,
\begin{equation}\label{Gielis-Closure-2}
\Theta=
\dfrac{4\pi\eta_2\mu_2}{\gcd(\mu_1,2\eta_2)}\ .
\end{equation}
In what follows, we take $\theta_a=0$ and $\theta_b=\Theta$.

For simplicity, we first restrict attention to the subfamily $\lambda=1$ in order to derive the effective spectrum of exponents for the Gielis curves. In this setting, the characteristic directions form the single sequence $\vartheta_\nu=2\pi\,\nu/m$, $\nu\in\mathbb{N}_0$, with alternating radial values
\begin{equation}\label{r_c-Gielis}
r_{c,\nu}=
\begin{cases}
a^{s_1/q}, & \text{if}\quad \nu\quad \text{even} , \\[2mm]
b^{s_2/q}, & \text{if}\quad \nu\quad \text{odd}\ .
\end{cases}
\end{equation}

For each $i$ with $0<s_i<1$, the characteristic directions associated with $s_i$ are divergent Puiseux cusps in the sense of Definition~\ref{def:puiseux-cusp}. At such a direction we write $\theta_c=\vartheta_\nu$ and denote the corresponding quantities by $r_{c,\nu}$, $A^\pm_{\nu,l}$ and $\alpha^\pm_{\nu,l}$. From the local expansion
\begin{equation*}
r(\theta)-r_{c,\nu}\sim
     \sum_{l\geq 0}A^\pm_{\nu,l}\,|\theta-\vartheta_\nu|^{\alpha^\pm_{\nu,l}}\ ,
\end{equation*}
we identify 
\begin{equation}\label{a_0-Gielis}
\alpha_{\nu,0}^\pm =
\begin{cases}
s_2, & \text{if}\quad \nu\quad \text{even} , \\[2mm]
s_1, & \text{if}\quad \nu\quad \text{odd},
\end{cases}
\qquad
|A_{\nu,0}^\pm|=
\begin{cases}
\displaystyle
\frac{a^{s_1/q+s_1}}{|q| b^{s_2}}\left(\frac{m}{4}\right)^{s_2}, & \text{if}\quad \nu\quad \text{even} , \\[6mm]
\displaystyle
\frac{b^{s_2/q+s_2}}{|q| a^{s_1}}\left(\frac{m}{4}\right)^{s_1}, & \text{if}\quad \nu\quad \text{odd}.
\end{cases}
\end{equation}
Hence the Puiseux exponents at $\vartheta_\nu$ are the elements of the set
\begin{equation}\label{eq:gielis-puiseux-exponents}
    \left\{n\alpha^\pm_{\nu,0}+2t\ :\ n, t\in\mathbb{N}_0\ ,\ n+2t\geq 1\right\},
\end{equation}
arranged increasingly as $\alpha^\pm_{\nu,0}<\alpha^\pm_{\nu,1}<\cdots$ after collecting coincident powers.
Substituting (\ref{eq:gielis-puiseux-exponents}) into the inclusion (\ref{eq:effective-spectrum}) gives
\begin{equation}\label{eq:gielis-spectrum}
\operatorname{Spec}(L_N-L)\subseteq{} 2\mathbb{N}\ \bigcup_{i: 0<s_i<1}\left\{2-s_i+ns_i+2t(1-s_i): n, t\in \mathbb{N}_0\right\}\ . 
\end{equation}
Here, the union emphasizes that the singular family associated with $s_i$ is included only when $0<s_i<1$. Since every even integer belongs to each singular family (take $n=2t+1$), the even exponents are resonant in the sense of Remark~\ref{rem:resonance}.

For general $\lambda>0$, the corresponding expressions are obtained from (\ref{r_c-Gielis}) and (\ref{a_0-Gielis}) by making the substitutions $a\to a/|\cos(\pi\nu/2\lambda)|$ and $m\to\lambda m$ for even $\nu$, and $b\to b/|\sin(\lambda\pi\nu/2)|$ for odd $\nu$. As expected, the inclusion (\ref{eq:gielis-spectrum}) remains unchanged, since $\lambda$ does not alter the local Puiseux exponents that determine the cusp structure. A detailed proof of this statement lies beyond the scope of the present paper.

With the extrapolation strategy, the Gielis test family, and the corresponding computational setting now established, the numerical framework is fully specified. The next section uses these ingredients to assess the theoretical refinement predictions derived above, focusing on the dominant convergence order, the normalized cusp coefficient, and invariance under radial scaling.

\section{Numerical Validation of the Refinement Predictions}
\label{Sec5}

In this section, we use the numerical framework developed above to examine the theoretical refinement predictions on closed Gielis curves. For the rational parameters $m=\mu_1/\mu_2$ and $\lambda=\eta_1/\eta_2$ defined above, we construct the initial angular partition as
\begin{equation}\label{Initial-Gielis-Partition}
h_0=\frac{2\pi}{K m\eta_1}\ ,\qquad
N_0=
\frac{2K\eta_1\eta_2\mu_1}
{\gcd(\mu_1,2\eta_2)}\ ,\qquad
K\in\mathbb{N}.
\end{equation}
In the symmetric case $a=b$, $s_1=s_2$, and $\lambda=1$, we instead take $N_0=K\mu_1$, with the same $h_0$. In both cases, $N_0h_0=\Theta$, with $\Theta$ given by the closure conditions (\ref{Gielis-Closure-1})--(\ref{Gielis-Closure-2}). This choice aligns the characteristic directions (\ref{eq:characteristic-directions}) with nodes of the initial partition and preserves this alignment under the binary refinement $N_k=2^kN_0$ of Assumption~\ref{assump:cusp-aligned}. The positive integer $K$ therefore controls the initial angular resolution, subject to the admissibility condition $N_0\geq 3$ to avoid a degenerate closed polygonal line. Note that the characteristic direction $\vartheta_0=0$ lies at the endpoints of $[0,\Theta]$; by Remark \ref{rem:endpointcusp}, the results of Section \ref{Sec3} apply to it as to an interior cusp.

We apply the generalized RR extrapolation developed in Sec.~\ref{subsec:asymptotic-hierarchy} to this sequence of partitions. At each level $k$, we compute the polygonal approximation $L(k,0)=L_{N_k}$ using the polar representation of the chords (\ref{eq12}), whereas the extrapolated approximations $L(k,j)$ are obtained from the recurrence (\ref{RR-g}), using, in increasing order, the exponents of the effective expansion (\ref{eq:LN-general-expansion}) corresponding to the regime of the curve, with each resonant even exponent repeated once (Remark \ref{rem:resonance}). For Gielis curves, we obtain these exponents from (\ref{eq:gielis-spectrum}). The process continues until the stopping criterion (\ref{ea-absolute}) is satisfied; in the computations below, we set $e_s=10^{-6}$. 

Algorithm~\ref{alg:gielis_RR} summarizes the complete procedure, combining the aligned discretization, the polygonal approximation in polar form, the effective exponents of Section \ref{Section: Gielis}, and the RR extrapolation into a single computational sequence. Its inputs are the geometric and angular parameters of the curve, together with $K$ and $e_s$; its outputs are $L(k,k)$, $e_a$, the final extrapolation level $k$, and the corresponding number of segments $N_k$. The complete sequence of exponents need not be constructed in advance, because at each level we incorporate only the next exponent required by the recurrence. Algorithm~\ref{alg:gielis_RR} assumes that $s_1$ and $s_2$ belong to $(0,1)\cup2\mathbb{N}$; corners ($s_i=1$) and non-even values $s_i>1$ are outside the scope of the present spectral analysis.

\begin{table}[H]
\footnotesize
\centering
\begin{tabular}{@{}p{0.96\linewidth}@{}}
\hline\hline
\textbf{ALGORITHM~\refstepcounter{algorithm}\thealgorithm\label{alg:gielis_RR}.}
Arc Length of Polar Curves with Known Asymptotic Structure: Gielis Curves \\
\hline
\end{tabular}

\vspace{2pt}

\begin{tabular}{@{}>{\raggedright\arraybackslash}p{0.18\linewidth}
>{\raggedright\arraybackslash}p{0.77\linewidth}@{}}

\textbf{Input:} &
$a,b,q,s_1,s_2,\mu_1,\mu_2,\eta_1,\eta_2,K,e_s$. \\

\textbf{Output:} &
$L(k,k),e_a,N_k,k$. \\

\hline

1: &
Define $m$, $\lambda$, and $r(\theta)$ using
Eq.~(\ref{Gielis-Eq}). \\

2: &
Determine $[\theta_a,\theta_b]$ using
Eqs.~(\ref{Gielis-Closure-1})--(\ref{Gielis-Closure-2}). \\

3: &
Construct the initial angular partition $(h_0,N_0)$ using
Eq.~(\ref{Initial-Gielis-Partition}) and its reduction for the symmetric case,
with $N_0\geq3$. \\

4: &
Set $k\leftarrow0$, $N\leftarrow N_0$,
$e_a\leftarrow\infty$, and compute $L(0,0)$ using
Eq.~(\ref{eq12}). \\

5: &
Initialize the ordered generation of the candidate effective exponents
$\{p_j\}_{j\geq1}$: for the regular case, $p_j=2j$, by (\ref{eq:regular-error-expansion}); in the presence of exponents
$0<s_i<1$, from Eq. (\ref{eq:gielis-spectrum}), removing
repeated exponents and then repeating each even exponent once (Remark \ref{rem:resonance}). \\

6: &
\textbf{while} $e_a>e_s$ \textbf{do} \\

7: &
\quad $k\leftarrow k+1$, \qquad $N\leftarrow2N$. \\

8: &
\quad Compute $L(k,0)$ using Eq.~(\ref{eq12}). \\

9: &
\quad Append the next exponent $p_k$ to the ordered sequence. \\

10: &
\quad \textbf{for} $j=1,\ldots,k$, compute $L(k,j)$ using
Eq.~(\ref{RR-g}). \\

11: &
\quad Evaluate the indicator $e_a$ using Eq.~(\ref{ea-absolute}). \\

12: &
\textbf{end while} \\

13: &
$N_k\leftarrow N$. \\

14: &
\textbf{Return} $L(k,k),e_a,N_k,k$. \\

\hline\hline
\end{tabular}
\end{table}

\begin{figure}[h]
\centering
\fbox{\includegraphics[width=0.90\linewidth]{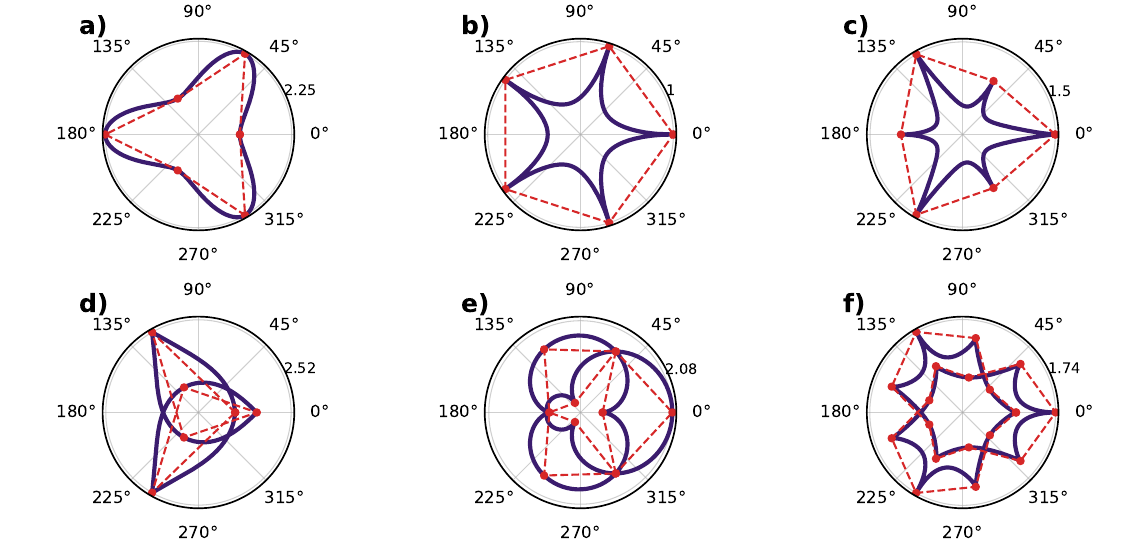}}
\caption{Examples of Gielis curves. The parameters $(a,b,s_1,s_2,q,m,\lambda)$ and the dominant exponent $\alpha^\star$ are as follows:
\textbf{a)} $\left(1,\tfrac{3}{2},2,2,1,6,1\right)$, regular (no cusps);
\textbf{b)} $\left(1,1,\tfrac{1}{2},\tfrac{1}{2},\tfrac{1}{2},5,1\right)$, $\alpha^\star=\tfrac{1}{2}$;
\textbf{c)} $\left(\tfrac{3}{2},1,\tfrac{1}{2},\tfrac{3}{4},\tfrac{1}{2},6,1\right)$, $\alpha^\star=\tfrac{3}{4}$;
\textbf{d)} $\left(1,2,2,2,\tfrac{3}{2},3,\tfrac{1}{3}\right)$, regular (no cusps);
\textbf{e)} $\left(2,1,\tfrac{2}{3},\tfrac{2}{3},-\tfrac{2}{3},2,\tfrac{3}{2}\right)$, $\alpha^\star=\tfrac{2}{3}$;
\textbf{f)} $\left(1,2,\tfrac{1}{2},\tfrac{4}{5},1,3,3\right)$, $\alpha^\star=\tfrac{4}{5}$.
The red dashed line shows the initial partition, constructed with $K=1$.}
\label{fig:gielis-examples}
\end{figure}

Fig.~\ref{fig:gielis-examples} illustrates the application of Algorithm~\ref{alg:gielis_RR} to six test curves. Curves (a)--(c), defined on $[0,2\pi]$, correspond, respectively, to the regular regime, the case with a single effective singular family, and the case with two effective singular families; curves (d)--(f) reproduce these same spectral configurations on the domain $[0,4\pi]$. In each case, the dashed polygonal line represents the initial discretization, whereas the higher-resolution contour corresponds to the polygonal line with $N_k$ segments attained at the final level $k$. The figure thus shows, for each curve, both the initial configuration of the algorithm and the geometric resolution obtained when the stopping criterion with tolerance $e_s$ is satisfied.

To independently assess the lengths produced by the algorithm, we also compute a reference length $L_{\mathrm{ref}}$ for each of the six curves from the arc-length integral (\ref{eq:arc-length-integral}). We subdivide the complete natural interval $[0,\Theta]$, determined by (\ref{Gielis-Closure-1})--(\ref{Gielis-Closure-2}), at the characteristic directions (\ref{eq:characteristic-directions}). On each subinterval $[\vartheta',\vartheta'']$ between two consecutive characteristic directions, we apply the change of variables
\begin{equation*}
\theta=
\vartheta'+(\vartheta''-\vartheta')\sin^2 t,
\qquad
0\leq t\leq\frac{\pi}{2},
\end{equation*}
followed by adaptive Gauss--Kronrod quadrature. The sum of the contributions from all subintervals defines $L_{\mathrm{ref}}$. We adopt a reference numerical tolerance of $10^{-11}$, well below the stopping tolerance $e_s=10^{-6}$. This computation serves only as an external validation reference and is not part of Algorithm~\ref{alg:gielis_RR}.

We then define the absolute validation error as
\begin{equation*}
e_v=
\left|
L(k,k)-L_{\mathrm{ref}}
\right|.
\end{equation*}
Whereas $e_a$, defined in (\ref{ea-absolute}), measures the variation between two consecutive diagonal approximations and determines the termination of the algorithm, $e_v$ compares the final result with an independent numerical reference. The results in Table~\ref{tab:validation} show $e_v<e_s$ for all six curves, establishing agreement between the generalized RR approximations and the reference values within the prescribed tolerance. Since $e_a$ and $e_v$ measure different quantities, they need not coincide, nor is there, in general, any systematic ordering between them. With the stricter tolerance $e_s=10^{-10}$, the same procedure reproduces $L_{\mathrm{ref}}$ to within $6\times10^{-11}$ for all six curves. Since the extrapolation for the singular curves (b), (c), (e) and (f) uses the exponents of (\ref{eq:gielis-spectrum}) well beyond the leading one, this agreement also supports the formal inclusion (\ref{eq:effective-spectrum}).

Table~\ref{tab:validation} jointly reports the quantities produced by the algorithm ($N_0$, $k$, $N_k$, $L(k,k)$, and $e_a$), together with the values $L_{\mathrm{ref}}$ and $e_v$ used for independent validation. The observed differences among curves in $k$ and $N_k$ should not yet be interpreted as a direct comparison among the different regimes, because the geometries, natural closure intervals, and initial discretizations are not shared among the curves. We isolate these dependencies later through experiments specifically designed for this purpose.

\begin{table}[htbp]
\centering
\small
\setlength{\tabcolsep}{4pt}
\caption{Numerical results for the curves in Fig. \ref{fig:gielis-examples}, with $K=1$ and $e_s=10^{-6}$.}
\label{tab:validation}
\begin{tabular}{ccccccccc}
\toprule
Curve & Regime & $N_0$ & $k$ & $N_k$ & $L(k,k)$ & $e_a$ & $L_{\mathrm{ref}}$ & $e_v$ \\
\midrule
a) & Regular & 6  & 7  & 768   & 12.419941717 & $3.91\times10^{-8}$ & 12.419941717 & $2.44\times10^{-10}$ \\
b) & Single  & 5  & 9 & 2560 & 7.656960818 & $6.35\times10^{-7}$ & 7.656960790  & $2.75\times10^{-8}$ \\
c) & Double  & 6  & 12 & 24576 & 10.873842938 & $7.32\times10^{-8}$ & 10.873842941 & $3.37\times10^{-9}$ \\
d) & Regular & 6  & 9  & 3072  & 36.996469569 & $1.03\times10^{-8}$ & 36.996469569 & $2.04\times10^{-11}$ \\
e) & Single  & 12 & 8 & 3072 & 20.170168449 & $7.24\times10^{-7}$ & 20.170168108 & $3.41\times10^{-7}$ \\
f) & Double  & 18 & 11 & 36864 & 18.759234858 & $1.89\times10^{-7}$ & 18.759234853 & $5.10\times10^{-9}$ \\
\bottomrule
\end{tabular}
\end{table}

Having verified the consistency of the approximations obtained, we now examine the role of the auxiliary parameter $K$. As $K$ increases, $h_0$ decreases and $N_0$ increases, so the initial discretization becomes finer, and the process may require a lower extrapolation level $k$. However, a reduction in $k$ does not necessarily imply a decrease in the geometric workload over the entire process.

To quantify this effect, we introduce the cumulative number of evaluated chords up to the termination level,
\begin{equation}\label{Ntotal}
\mathscr{N}(K)
=
\sum_{j=0}^{k(K)}N_j
=
N_0(K)\left[2^{k(K)+1}-1\right].
\end{equation}
This quantity counts the chords used to construct the polygonal approximations $L(j,0)$, $0\leq j\leq k$.  The extrapolations $L(j,j')$, with $1\leq j'\leq j$, require no new geometric evaluations because they are obtained through algebraic combinations of previously computed values. Therefore, $N_k$ characterizes the resolution of the final polygonal line, whereas $\mathscr{N}$ measures the cumulative geometric workload throughout the process.

For simplicity, we examine the dependence on $K$ using the regular curve in Fig.~\ref{fig:gielis-examples}(a), thereby avoiding the additional numerical burden associated with singular configurations. For this curve, Eq.~(\ref{Initial-Gielis-Partition}) gives $N_0=6K$. We perform a sweep over the integers $1\leq K\leq5000$; for each value, we rerun Algorithm~\ref{alg:gielis_RR} until the stopping criterion (\ref{ea-absolute}) is satisfied and determine the corresponding $\mathscr{N}(K)$.

Within the explored interval, the minimum of $\mathscr{N}$ occurs at $K=10$, with $N_0=60$, $k=3$, $N_k=480$, and $\mathscr{N}=900$. In contrast, the first value for which the process terminates with $k=1$ is $K=1976$, with $N_0=11856$, $N_k=23712$, and $\mathscr{N}=35568$. In this example, reducing the extrapolation depth from $k=3$ to $k=1$ therefore requires approximately $39.5$ times more chord evaluations. The transition follows directly from the discrete nature of the stopping criterion: consecutive values of $K$ may produce different final levels when $e_a$ crosses the prescribed tolerance.

\begin{figure}[H]
\centering
\fbox{\includegraphics[width=0.9\linewidth]{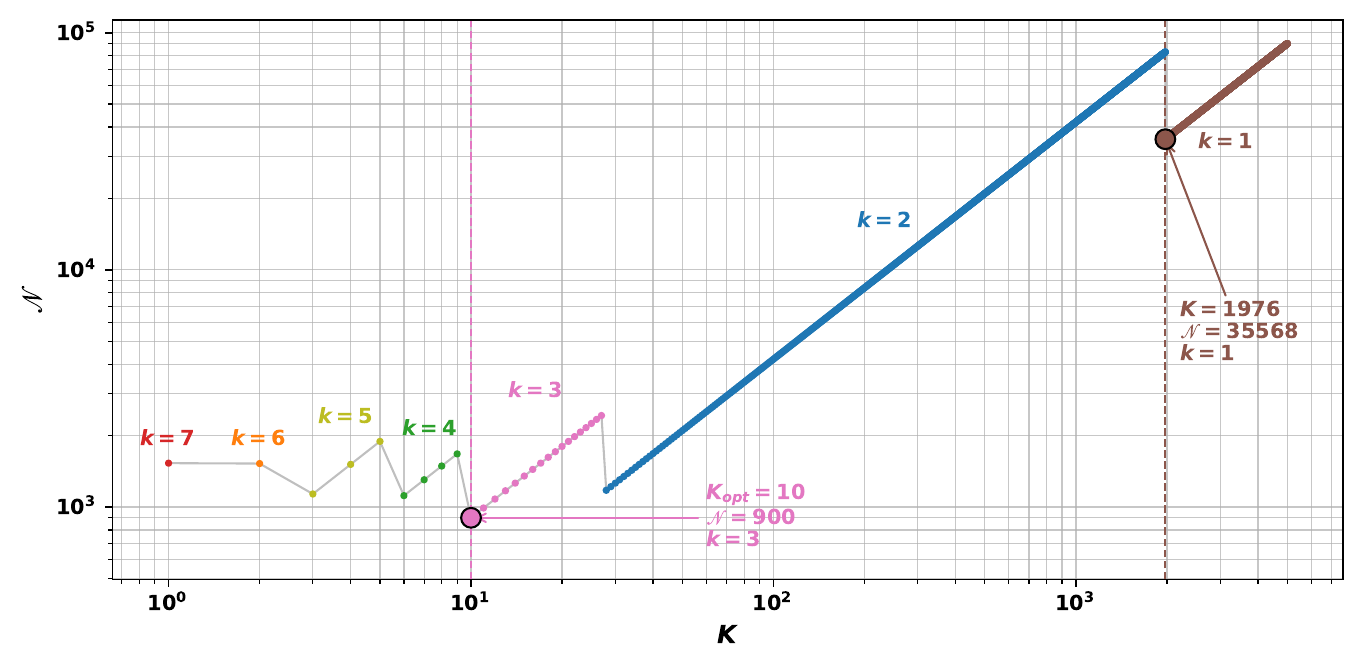}}
\caption{Cumulative number of evaluated chords $\mathscr{N}$ as a function of the parameter $K$ for the curve in Fig.~\ref{fig:gielis-examples}(a), with $e_s=10^{-6}$ and $1\leq K\leq5000$. The colors identify the final extrapolation level $k$. Markers indicate the minimum over the explored interval ($K=10$) and the first value for which $k=1$ ($K=1976$).}
\label{fig:workload-K}
\end{figure}

The stepwise structure in Fig.~\ref{fig:workload-K} is explained by the discrete nature of $k(K)$. Over any interval of $K$ values for which $k$ remains constant, $N_0(K)$ is linear in $K$ and, by (\ref{Ntotal}), so is $\mathscr{N}(K)$. When an increase in the initial resolution allows $k$ to decrease, the factor $2^{k+1}-1$ changes discretely and may produce an abrupt decrease in $\mathscr{N}$. The nonmonotonic behavior thus results from the combination of the linear growth of $N_0(K)$ and the discrete changes in the extrapolation level.

This example is not intended to solve the general problem of selecting an optimal value of $K$. Such a choice depends on the prescribed tolerance, the geometry, and the singular structure of the curve and therefore constitutes a numerical optimization problem distinct from the one considered here. We use the preceding analysis only to clarify the role of $K$ and to distinguish among the initial resolution $N_0$, the extrapolation level $k$, the final resolution $N_k$, and the cumulative geometric workload $\mathscr{N}$.

With the initial discretization, the RR extrapolation, its independent validation, and the interpretation of the refinement quantities now established, we next use this algorithmic framework as a common basis for three numerical experiments. These experiments examine, respectively, the influence of the normalized cusp coefficient for the same leading order, the invariance under radial homotheties, and the comparison between curves with different leading convergence orders. In these experiments, the refinement level $k_\tau$ is measured directly as the smallest $k\geq0$ such that $|L(k,k)-L_{N_k}|/L(k,k)\leq\tau$, where the extrapolated value $L(k,k)$, computed with $e_s=10^{-10}$, serves as reference; its relative error is several orders of magnitude below the tolerances $\tau$ considered. These measured levels are then compared with the asymptotic predictions of Corollaries~\ref{cor:cusp-refinement}--\ref{cor:cusp-comparison} and Remark~\ref{rem:different-orders}.

\medskip
\noindent\textbf{Experiment 1: Same Leading Order and Different Refinement Difficulty.}

The first experiment compares two curves with the same dominant singular exponent, $s=2/3$, and therefore the same leading convergence order $p^\star=4/3$, while preserving the same initial discretization. The curves differ only in their geometry and, consequently, in the normalized cusp coefficient $D_c/L$. For $q=s_1=s_2=2/3$, $m=4$ and $\lambda=1$, Eq.~(\ref{Gielis-Eq}) reduces to the superellipse
\begin{equation*}
r(\theta)=\left(\left|\frac{\cos\theta}{a}\right|^{2/3}+\left|\frac{\sin\theta}{b}\right|^{2/3}\right)^{-3/2},
\end{equation*}
whose arc length admits the closed form  $L=4(a^2+ab+b^2)/(a+b)$ \cite{rodriguez2026}. For $\mathscr{C}_1$ ($a=b=1$), which is the astroid, this gives $L=6$, and for $\mathscr{C}_2$ ($a=1$, $b=16$), $L\approx 64.23529412$. The values of $L(k,k)$ in Table~\ref{tab:exp1} agree with both, thereby providing an additional exact validation.
This isolates the dependence predicted by Corollary~\ref{cor:cusp-comparison}, according to which, for a common $p^\star$, the curve with the larger value of $D_c/L$ should require a higher refinement level.
\begin{table}[htbp]
\centering
\caption{Numerical results for Experiment 1. The parameters $(a,b,s_1,s_2,q,m,\lambda)$ and the dominant exponent $\alpha^\star$ are as follows:
$\mathscr{C}_1$: $\left(1,1,\tfrac{2}{3},\tfrac{2}{3},\tfrac{2}{3},4,1\right)$, $\alpha^\star=\tfrac{2}{3}$;
$\mathscr{C}_2$: $\left(1,16,\tfrac{2}{3},\tfrac{2}{3},\tfrac{2}{3},4,1\right)$, $\alpha^\star=\tfrac{2}{3}$.
The lengths $L(k,k)$ are obtained with $e_s=10^{-10}$, and the levels $k_\tau$ with $\tau=10^{-6}$.}
\label{tab:exp1}
\begin{tabular}{cccccccc}
\toprule
Curve & $p^\star$ & $k$ & $L(k,k)$ & $D_c$ & $D_c/L$ & $k_\tau$ & $N_{k_\tau}$ \\
\midrule
$\mathscr{C}_1$ & 1.333333 & 11 & 6.00000000  & 5.33333333  & 0.88888889 & 13 & 32768 \\
$\mathscr{C}_2$ & 1.333333 & 14 & 64.23529412 & 23.65185682 & 0.36820656 & 12 & 16384 \\
\bottomrule
\end{tabular}
\end{table}

Numerically, we obtain $k_{\tau,1}-k_{\tau,2}=1$ and $N_{k_{\tau,1}}/N_{k_{\tau,2}}=2$, compared with the asymptotic predictions $0.9536$ and $1.9367$, respectively. The close agreement between these results confirms that the ratio $D_c/L$ correctly reproduces the difference in refinement difficulty when the leading order is the same.

\medskip
\noindent\textbf{Experiment 2: Invariance under Radial Homothety.}

The second experiment tests scale invariance by constructing $\mathscr{C}_2=\rho\,\mathscr{C}_1$, with $\rho=3$, while preserving the singular exponents $s=2/3$ and the angular structure. Under this transformation, both $L$ and $D_c$ should scale linearly with $\rho$, whereas $D_c/L$, the required refinement level, and the final number of segments should remain unchanged, as predicted by Corollary \ref{cor:cusp-comparison}. Numerically,
\begin{equation*}
    \frac{L_2}{L_1}=3\ ,\qquad \frac{D_{c,2}}{D_{c,1}}=3\ ,\qquad \frac{D_{c,2}/L_2}{D_{c,1}/L_1}=1\ ,
\end{equation*}
together with $k_{\tau,2}-k_{\tau,1}=0$ and $N_{k_{\tau,1}}/N_{k_{\tau,2}}=1$.
\begin{table}[htbp]
\centering
\caption{Numerical results for Experiment 2. The parameters $(a,b,s_1,s_2,q,m,\lambda)$ and the dominant exponent $\alpha^\star$ are as follows:
$\mathscr{C}_1$: $\left(1,1,\tfrac{2}{3},\tfrac{2}{3},\tfrac{3}{2},2,5\right)$, $\alpha^\star=\tfrac{2}{3}$;
$\mathscr{C}_2$: $\left(3^{9/4},3^{9/4},\tfrac{2}{3},\tfrac{2}{3},\tfrac{3}{2},2,5\right)$, $\alpha^\star=\tfrac{2}{3}$.
The lengths $L(k,k)$ are obtained with $e_s=10^{-10}$, and the levels $k_\tau$ with $\tau=10^{-6}$.}
\label{tab:exp2}
\begin{tabular}{cccccccc}
\toprule
Curve & $p^\star$ & $k$ & $L(k,k)$ & $D_c$ & $D_c/L$ & $k_\tau$ & $N_{k_\tau}$ \\
\midrule
$\mathscr{C}_1$ & 1.333333 & 11 & 8.89018432  & 12.00741858 & 1.35063775 & 12 & 40960 \\
$\mathscr{C}_2$ & 1.333333 & 12 & 26.67055297 & 36.02225574 & 1.35063775 & 12 & 40960 \\
\bottomrule
\end{tabular}
\end{table}

The extrapolation levels $k$ in Table~\ref{tab:exp2} differ because the stopping criterion (\ref{ea-absolute}) is absolute and therefore not scale invariant: with the tolerance scaled as $\rho\, e_s$, the curve $\mathscr{C}_2$ terminates at $k=11$, as $\mathscr{C}_1$ does. The scale-invariant quantity is the relative refinement level $k_\tau$.

The experiment therefore reproduces both the dimensional scaling and the invariance of the refinement requirement under radial homothety.

\medskip
\noindent\textbf{Experiment 3: Different Dominant Singularity Orders.}

The third experiment examines the situation described in Remark~\ref{rem:different-orders}, where the leading orders differ and $D_c/L$ alone no longer determines the refinement hierarchy. We take $a=2$, $b=1$, $q=2/3$, $m=6$, and $\lambda=1$, with $s=2/5$ for $\mathscr{C}_1$ and $s=4/5$ for $\mathscr{C}_2$. Thus, $p_1^\star=8/5$ and $p_2^\star=6/5$, and the initial discretization is $N_0=6$, $h_0=\pi/3$. The comparison now involves the full asymptotic difficulty coefficient $\chi$. 
\begin{table}[htbp]
\centering
\small
\setlength{\tabcolsep}{4pt}
\caption{Numerical results for Experiment 3. The parameters $(a,b,s_1,s_2,q,m,\lambda)$ and the dominant exponent $\alpha^\star$ are as follows:
$\mathscr{C}_1$: $\left(2,1,\tfrac{2}{5},\tfrac{2}{5},\tfrac{2}{3},6,1\right)$, $\alpha^\star=\tfrac{2}{5}$;
$\mathscr{C}_2$: $\left(2,1,\tfrac{4}{5},\tfrac{4}{5},\tfrac{2}{3},6,1\right)$, $\alpha^\star=\tfrac{4}{5}$.
The lengths $L(k,k)$ are obtained with $e_s=10^{-10}$.}
\label{tab:exp3}
\begin{tabular}{ccccccccc}
\toprule
Curve & $\alpha^\star$ & $p^\star$ & $|C(\alpha^\star)|$ & $k$ & $L(k,k)$ & $D_c$ & $D_c/L$ & $\chi$ \\
\midrule
$\mathscr{C}_1$ & 0.4 & 1.6 & $0.74860874$ & 13 & 10.65929842 & 8.39469532 & 0.78754670 & 0.29478217 \\
$\mathscr{C}_2$ & 0.8 & 1.2 & $0.04674889$ & 13 & 13.35573630 & 8.85105094 & 0.66271531 & 0.01549060 \\
\bottomrule
\end{tabular}
\end{table}
\begin{figure}[h]
\centering
\fbox{\includegraphics[width=0.8\linewidth]{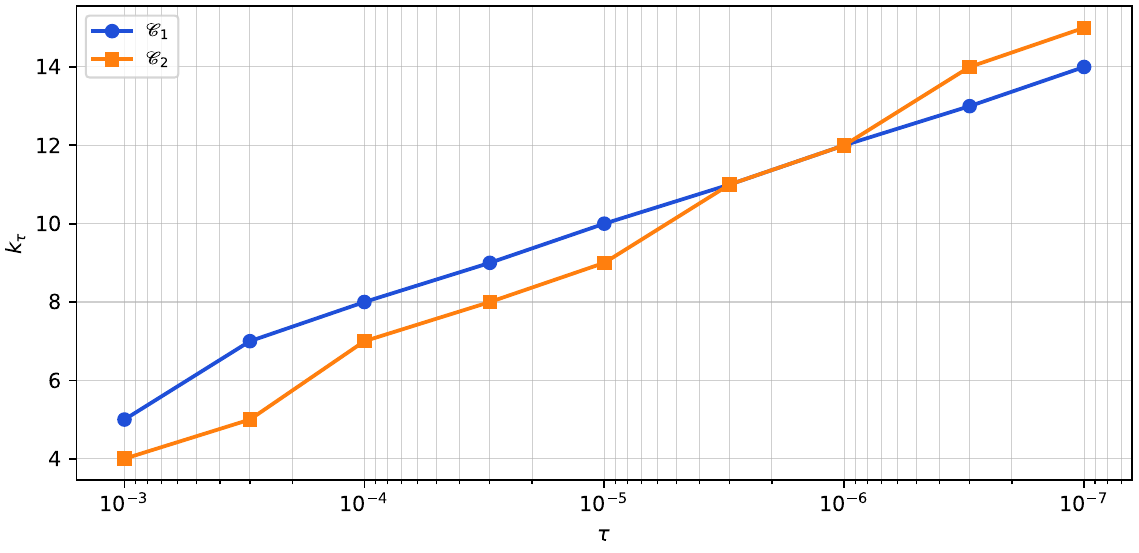}}
\caption{Refinement level $k_\tau$ as a function of the relative tolerance $\tau=10^{-3},\,3\times10^{-4},\,10^{-4},\,3\times10^{-5},\,10^{-5},\,3\times10^{-6},\,10^{-6},\,3\times10^{-7},\,10^{-7}$ for the curves $\mathscr{C}_1$ and $\mathscr{C}_2$ in Experiment 3.}\label{fig:refinement-crossover}
\end{figure}

As predicted by Remark~\ref{rem:different-orders}, the refinement hierarchy changes as the tolerance decreases (Fig.~\ref{fig:refinement-crossover}). For moderate tolerances, $\mathscr{C}_1$ requires more refinement because $\chi_1\gg\chi_2$. However, as the tolerance becomes more restrictive, the lower convergence order of $\mathscr{C}_2$, $p_2^\star=6/5$, progressively dominates the comparison.

The continuous asymptotic model predicts the crossover at $\tau_c=2.25\times 10^{-6}$.
Because $k_\tau$ takes integer values, the transition appears numerically as a short plateau with $k_{\tau,1}=k_{\tau,2}$, followed by the reversal $k_{\tau,2}>k_{\tau,1}$. This provides a direct numerical illustration of the tolerance-dependent refinement hierarchy predicted in Remark \ref{rem:different-orders}.

\section{Conclusions}\label{Conclusions}

Starting from an exact polar-normal representation of the polygonal arc length, we developed an asymptotic framework for continuous piecewise-regular polar curves with finitely many divergent Puiseux cusps. The main theoretical result is the rigorous determination of the dominant term of the polygonal-length error under cusp-aligned refinement,

\[
L_N-L=\frac{C(\alpha^\star)}{2}\,D_c\,h^{p^\star}+o\big(h^{p^\star}\big),\qquad p^\star=2-\alpha^\star,\quad \alpha^\star=\max_{1\le\widehat{\jmath}\le J}\{\alpha^-_{\widehat{\jmath},0},\alpha^+_{\widehat{\jmath},0}\},\quad 1<p^\star<2 ,
\]
with $D_c$ given by (\ref{eq:alpha-star}).

This result rests on an exact decomposition of each chord, and of the speed, into a radial and an angular part. Near each cusp, the radial parts of the polygon and of the curve coincide exactly, since both reduce by telescoping to the same radial variation; this explains the complete cancellation of the apparently dominant singular contributions of orders $h^{\alpha_l^\pm}$. The surviving error is carried by the angular parts, and the constant $C(\alpha)$ admits a geometric interpretation as the scaled sum of the chord-minus-arc defects of the cells near the cusp. Its strict negativity for $0<\alpha<1$ guarantees that $p^\star$ is the dominant convergence order of the polygonal approximation, regardless of the number of cusps.

Beyond the dominant term, the local structure of the coefficients of the chord expansion near the cusp leads, through a formal termwise application of generalized Euler–Maclaurin expansions, to an effective error spectrum whose singular exponents are determined by the Puiseux exponents. At the first order, this formal expansion reproduces the exact cancellation described above. As $\alpha^\star\to0^+$, the dominant convergence order approaches two, and the exponents generated by the leading Puiseux exponents alone approach even integers; in the absence of divergent Puiseux cusps, the classical even-power spectrum is recovered. Together, the rigorous leading order and the formal spectrum provide the basis for the generalized Richardson–Romberg extrapolation.

The resulting asymptotic coefficients also provide quantitative refinement criteria that distinguish the effects of local cusp geometry from those of singularity order. For curves sharing the same dominant Puiseux exponent, the normalized cusp coefficient $D_c/L$ governs the leading-order refinement requirement and is invariant under radial homotheties. When the dominant exponents differ, the refinement hierarchy depends on both the leading relative-error coefficients and the convergence orders, with the latter ultimately prevailing in the asymptotic regime.

The numerical experiments with Gielis curves support the theoretical predictions across regular and singular configurations. The generalized Richardson–Romberg procedure, driven by the effective spectrum, yields arc-length approximations that agree with independent numerical references to within $6\times10^{-11}$ and with the exact lengths available for superellipses, which also provides indirect evidence for the higher exponents of the formal spectrum. The experiments further confirm the predicted refinement behavior, its invariance under radial scaling, and its dependence on the prescribed tolerance. These results demonstrate the relevance of incorporating the local singularity structure into both the extrapolation procedure and the selection of the angular discretization.

Several extensions remain open. The first is a rigorous justification of the higher-order terms of the effective spectrum; the radial–angular decomposition, which avoids the interchange of limits underlying the formal derivation, appears to be a natural starting point. The second concerns piecewise-regular curves with ordinary corners, where the main question is whether the classical even-power spectrum is preserved despite the discontinuity of the one-sided derivatives. The third concerns angular partitions not aligned with the singularities. In that case, the exact radial cancellation may fail in the cell containing the cusp, and the challenge is to determine how the relative position of the cusp within that cell affects the cancellation mechanism, the effective error spectrum, and the corresponding convergence orders.

\section*{Data and Code Availability}

The Python scripts used to generate the numerical results and reproduce the computational experiments reported in this article are openly available in Zenodo at \url{https://doi.org/10.5281/zenodo.23064795}.

\appendix
\section*{Appendix: Auxiliary Results}

\setcounter{equation}{0}
\renewcommand{\theequation}{A.\arabic{equation}}
\renewcommand{\theHequation}{A.\arabic{equation}}

\setcounter{theorem}{0}
\renewcommand{\thetheorem}{A.\arabic{theorem}}
\renewcommand{\theHtheorem}{A.\arabic{theorem}}

Theorem \ref{thm:singlecusp} uses Proposition \ref{prop:C-zeta} and Lemma \ref{lem:chordarc}. Lemma \ref{lem:zeta-cancellation} is not needed for Theorem \ref{thm:singlecusp}; it shows that the formal termwise expansion of Remark \ref{rem:effective-spectrum}, with the coefficients (\ref{cn0}) of Theorem \ref{lem:midpoint-spectrum}, reproduces the cancellation of the terms of orders $h^{\alpha_l^\pm}$ established by (\ref{eq:P8}).

\begin{proposition}[Convergence and negativity of $C(\alpha)$]\label{prop:C-zeta}
For $0<\alpha<1$, the series (\ref{eq:Calpha}) converges absolutely and $C(\alpha)<0$.

\end{proposition}
\begin{proof}
For $m\ge1$, set $x=m+1/2\ge3/2$. For $\gamma\in\{\alpha,\,2-\alpha\}$, the binomial expansions of $(x\pm 1/2)^{\gamma}$ converge absolutely, and subtracting them gives
\begin{equation}
(m+1)^{\gamma}-m^{\gamma}=\gamma\,x^{\gamma-1}\Big[1+\frac{(\gamma-1)(\gamma-2)}{24\,x^2}+O(x^{-4})\Big].
\end{equation}
Taking $\gamma=\alpha$ for the first term of $c_m(\alpha)$ and $\gamma=2-\alpha$ for the second, the leading terms $x^{1-\alpha}/\alpha$ cancel, and
\begin{equation}
c_m(\alpha)=-\frac{(1-\alpha)^2}{12\,\alpha}\,x^{-1-\alpha}\big(1+O(x^{-2})\big).
\end{equation}
Since $1+\alpha>1$, the series (\ref{eq:Calpha}) converges absolutely.

To establish the negativity of $C(\alpha)$, the strict
Cauchy--Schwarz inequality gives, for every $m\geq0$,
\begin{equation}
1=\left(\int_m^{m+1}
x^{(\alpha-1)/2}x^{(1-\alpha)/2}\,dx\right)^2<
\left(\int_m^{m+1}x^{\alpha-1}\,dx\right)
\left(\int_m^{m+1}x^{1-\alpha}\,dx\right)
\end{equation}
where strictness follows from $0<\alpha<1$. Hence,
\begin{equation}
\frac{1}{(m+1)^\alpha-m^\alpha}
<
\frac{(m+1)^{2-\alpha}-m^{2-\alpha}}
{\alpha(2-\alpha)}.    
\end{equation}
Thus every term of (\ref{eq:Calpha}) is strictly negative, and consequently $C(\alpha)<0$.
\end{proof}

\begin{lemma}[Chord--arc inequality]\label{lem:chordarc}
Let a regular $C^2$ plane arc have length $s$ and curvature bounded in absolute
value by $\widehat\kappa$. Then the length $\ell$ of its chord satisfies
\begin{equation*}
0\le s-\ell\le\frac{\widehat\kappa^2s^3}{24}.
\end{equation*}
\end{lemma}

\begin{proof}
The lower bound holds because no chord is longer than its arc. For the upper
bound, parametrize the arc by arc length, $\boldsymbol\gamma:[0,s]\to\mathbb R^2$,
and write its unit tangent as
$\mathbf T(t)=\boldsymbol\gamma'(t)=(\cos\omega(t),\sin\omega(t))$, with
$\omega\in C^1$. The signed curvature is then $\kappa=\omega'$, so
$|\omega'|\le\widehat\kappa$ and
\begin{equation*}
|\omega(t)-\omega(s/2)|=\left|\int_{s/2}^t \omega'(u)du\right|\le\widehat\kappa\,|t-s/2|,\qquad t\in[0,s].
\end{equation*}
We project the chord vector
$\mathbf d=\boldsymbol\gamma(s)-\boldsymbol\gamma(0)=\displaystyle\int_0^s\mathbf T(t)\,dt$
onto the tangent at the midpoint $\mathbf T(s/2)$. Since $\ell=\|\mathbf d\|\ge\mathbf d\cdot\mathbf T(s/2)$
and $\cos x\ge 1-x^2/2$ for all real $x$,
\begin{equation*}
\ell\ \ge\ \int_0^s\cos\bigl(\omega(t)-\omega(s/2)\bigr)\,dt
\ \ge\ \int_0^s\Bigl[1-\frac{\widehat\kappa^{2}}{2}\Bigl(t-\frac s2\Bigr)^{2}\Bigr]dt
\ =\ s-\frac{\widehat\kappa^{2}s^{3}}{24}. \qedhere
\end{equation*}
\end{proof}

\begin{lemma}[Hurwitz-zeta cancellation identity]\label{lem:zeta-cancellation}
Let $\alpha>0$. Then
\begin{equation*}
\sum_{n=0}^{\infty}
\frac{(-\alpha)_{2n+1}}
{2^{2n}(2n+1)!}
\zeta\left(1-\alpha+2n,\frac32\right)
=1,
\end{equation*}
where, for $\alpha=2k$, $k\in\mathbb{N}$,
the term corresponding to $n=k$ is understood
by analytic continuation as $1/[2^{2k}(2k+1)]$.
\end{lemma}

\begin{proof}
 For fixed $s$, the Hurwitz zeta function $\zeta(s,z)$ is analytic with respect to its second argument for $\operatorname{Re}z>0$, and its derivatives satisfy
 \begin{equation*}
\frac{\partial^n}{\partial z^n}\zeta(s,z)
=
(-1)^n(s)_n\zeta(s+n,z).
 \end{equation*}
The apparent singularities on the right-hand side are removable. In particular, for $\alpha\to2k$,
\begin{equation*}
(-\alpha)_{2k+1}
=-(2k)!(\alpha-2k)+O((\alpha-2k)^2),\qquad
\zeta\left(1-\alpha+2k,\frac32\right)
=-\frac{1}{\alpha-2k}+O(1).
\end{equation*}
Hence, the term corresponding to $n=k$ has the limiting value $1/[2^{2k}(2k+1)]$, as stated.

Expanding $\zeta(-\alpha,z)$ about $z=3/2$, one obtains
\begin{equation*}
\zeta\!\left(-\alpha,\frac32+t\right)
=
\sum_{n=0}^{\infty}
\frac{(-1)^n(-\alpha)_n}{n!}
\zeta\!\left(-\alpha+n,\frac32\right)t^n,
\qquad |t|<\frac32. 
\end{equation*}

Evaluating this expansion at $t=-1/2$ and $t=1/2$, and subtracting, the even powers cancel, while the odd powers yield
\begin{equation*}
\zeta(-\alpha,1)-\zeta(-\alpha,2)
=
\sum_{n=0}^{\infty}
\frac{(-\alpha)_{2n+1}}
{2^{2n}(2n+1)!}
\zeta\left(1-\alpha+2n,\frac32\right).    
\end{equation*}

Finally, the shift relation for the Hurwitz zeta function, $
\zeta(s,z+1)=\zeta(s,z)-z^{-s}$, with $s=-\alpha$ and $z=1$, gives $
\zeta(-\alpha,1)-\zeta(-\alpha,2)=1
$. Therefore,
\begin{equation*}
\sum_{n=0}^{\infty}
\frac{(-\alpha)_{2n+1}}
{2^{2n}(2n+1)!}
\zeta\left(1-\alpha+2n,\frac32\right)
=1.   \qedhere
\end{equation*}
\end{proof}

Taking $\alpha=\alpha_l^\pm$ and using (\ref{cn0}), Lemma \ref{lem:zeta-cancellation} shows that, in the formal expansion of Remark \ref{rem:effective-spectrum}, the contributions of order $h^{\alpha_l^\pm}$ from the regular sums cancel those of the cusp-adjacent segment, $\operatorname{sgn}(A_0^\pm)A_l^\pm h^{\alpha_l^\pm}$. This is the scaled counterpart of the telescoping sum of  (\ref{eq:P8}) over the cells: the shift relation $\zeta(-\alpha,1)-\zeta(-\alpha,2)=1$ is the regularized form of $\displaystyle\sum_{m\ge0}\big[(m+1)^{\alpha}-m^{\alpha}\big]$ telescoping.


\end{document}